\documentclass[reqno]{amsart}
\usepackage[T1]{fontenc}
\usepackage{amssymb}
\usepackage{booktabs,microtype,tikz,enumitem,needspace}
\DeclareMicrotypeSet[expansion]{body}{encoding={T1,OT1},family={rm*,sf*},size={normalsize}}
\UseMicrotypeSet[expansion]{body}
\setlist[enumerate]{label=\textup{(\roman*)},leftmargin=2.5em,itemsep=2pt,topsep=4pt}
\usepackage[unicode,hidelinks,bookmarksnumbered]{hyperref}
\usepackage{bookmark}
\numberwithin{figure}{section}
\numberwithin{table}{section}
\numberwithin{equation}{section}
\theoremstyle{plain}
\newtheorem{theorem}{Theorem}[section]
\newtheorem{lemma}{Lemma}[section]
\newtheorem{proposition}{Proposition}[section]
\newtheorem{corollary}{Corollary}[section]
\theoremstyle{definition}
\newtheorem{definition}{Definition}[section]
\theoremstyle{remark}
\newtheorem{remark}{Remark}[section]

\title[Improved singular Zienkiewicz elements]
  {Improved singular Zienkiewicz elements\\
   in arbitrary dimension}
\author{Tairui Bei}
\author{Yuwen Li}
\address[Tairui Bei and Yuwen Li]{School of Mathematical Sciences,
Zhejiang University, 866 Yuhangtang Road, Hangzhou, Zhejiang 310058,
People's Republic of China}
\email[Tairui Bei]{lasswetzpatz@zju.edu.cn}
\email[Yuwen Li]{liyuwen@zju.edu.cn}

\begin{document}

\begin{abstract}
We modify the rational bubbles of the singular Zienkiewicz triangle so that
their sum is the cubic bubble of the triangle. As a result, the order of interpolation error is raised by 1 without changing the 12 degrees of
freedom. Extending this idea to tetrahedra, we construct a $C^1$ element
with 64 degrees of freedom whose shape function space contains $P_5$.
More generally, for every
$d\ge2$ and $k\ge 2^{d-1}+1$ we construct a $C^1$ element on a
$d$-simplex containing $P_k$. On each facet we use the polynomial
$C^1$ element in dimension $d-1$ for the function value trace and polynomials of degree
at most $k-1$ for the normal derivative trace. We prove unisolvence and an interpolation error estimate of
order $k-1$ in $H^2$. As an application of the improved singular Zienkiewicz triangular element, we
derive a divergence-free Stokes element with 12 degrees of freedom
per triangle for the velocity.
Compared with the lowest-order Guzm\'an--Neilan Stokes element, it raises
the order of velocity accuracy from 1 to 2 without adding extra
degrees of freedom.
\end{abstract}
\maketitle

\section{Introduction and preliminaries}\label{sec:intro}

Conforming finite element methods for the Kirchhoff plate, and more
generally for the biharmonic equation, require the discrete space to be
a subspace of $H^2(\Omega)$ together with the prescribed boundary
conditions. In two dimensions $H^2(\Omega)\subset C^0(\overline\Omega)$,
and a space of piecewise polynomials is contained in $H^2(\Omega)$ if
and only if the traces of the function and of its normal derivative
agree across every interior edge, that is, if and only if the space
is $C^1$-conforming.

The classical quintic Argyris triangle~\cite{Argyris} is
$C^1$-conforming and $C^2$ at the vertices. Its degrees of freedom (DOFs)
are the function value, gradient and Hessian at each vertex and the normal
derivative at each edge midpoint. More generally, Bramble and
Zl\'amal~\cite{BrambleZlamal} achieved $C^r$ continuity on triangles
using polynomials of degree $4r+1$ and derivatives up to order $2r$
at the vertices. In three dimensions, the $C^1$ tetrahedral element of
degree~$9$ in~\cite{Zenisek} requires derivatives to agree up to order~$2$
on the edges and up to order~$4$ at the vertices. This construction
extends to all degrees $k\ge9$ on tetrahedra~\cite{Zhang3}.

Recently,
Hu, Lin and Wu~\cite{HuLinWu} constructed simplicial finite elements
of arbitrarily high smoothness in any dimension. For $C^r$ conformity
in dimension $d$, they specify continuity of order $m_s=2^{s-1}r$
on faces of codimension $s$. Their DOFs are unisolvent on $P_k(T)$
for every $k\ge 2^dr+1$. One may ask how much of the extra smoothness is necessary.
It is proved in \cite{HuLinWuYuan} that the full space of piecewise
polynomials of degree at most $k$ with continuity orders $r=m_1\le\cdots\le m_d$  admits
a finite element construction on general simplicial triangulations
if and only if $m_{s+1}\ge 2m_s$, $k\ge 2m_d+1$.
In particular, $C^1$ conformity requires $k\ge 2^d+1$ in this
class of superspline spaces.

For the biharmonic equation, relaxing $C^1$ continuity allows the
use of quadratic polynomials in dimension $d\ge2$, as in the nonconforming
Morley element~\cite{WangXuMorley}. The Morley triangle has only $6$~DOFs,
compared with $21$ DOFs for the Argyris triangle.
For elliptic equations of order $2m$, nonconforming finite elements have been constructed in ~\cite{WangXu,WuXu,LiWu}.
For $m\le d$, Chen and Huang~\cite{ChenHuangNCVEM} constructed
$H^m$-nonconforming virtual elements of any degree $k\ge m$ on polytopes.
Their shape functions are defined implicitly by local polyharmonic
boundary value problems.
Later, $H^m$-conforming
virtual elements were constructed in ~\cite{ChenHuangWeiVEM}.

Let us return to $C^1$ conformity on the triangle. The normal derivative
of a polynomial shape function $p\in P_k(T)$ has degree at most $k-1$
on each edge and requires $k$ independent interpolation conditions.
For a cubic shape function $p$, we should specify the function and gradient values at each vertex, as well as 
the normal derivative at midpoints of each edge. This gives $12$ interpolation conditions,
whereas $\dim P_3(T)=10$.

The Hsieh--Clough--Tocher triangle~\cite{CloughTocher,CiarletCT}
has precisely these $12$~DOFs. Joining the triangle barycenter to its vertices, one takes a cubic polynomial on each of the three
subtriangles. A finer subdivision permits the use of quadratics,
as in the Powell--Sabin triangle~\cite{PowellSabin}. The tetrahedral
analogue of the Clough--Tocher split is the Alfeld split~\cite{Alfeld}.
The construction in~\cite{LinSpeleersWu} gives $C^r$ elements on the
Alfeld split in any dimension. For $r=1$ it yields a $C^1$ macroelement
of degree $2^{d-1}+1$.

One may avoid subdividing the triangle by allowing rational shape
functions in its interior. To impose the midpoint interpolation conditions
independently, Zienkiewicz~\cite{Zienkiewicz} introduced one rational
bubble per edge. Each vanishes on $\partial T$ and has a nonzero normal
derivative only on its associated edge. The resulting singular
Zienkiewicz (SZ) element is $C^1$-conforming and has $12$~DOFs~\cite{Ciarlet}.
For an extension to rational $C^r$ elements on triangles,
see~\cite{KouaBrou}. The SZ shape function space $Z^s(T)$ contains
$P_2(T)$. No linear combination of the three rational bubbles reproduces
the cubic bubble $b_T=\lambda_0\lambda_1\lambda_2$, which spans the
common kernel of the vertex DOFs on $P_3(T)$. Thus
$P_3(T)\not\subset Z^s(T)$, and the interpolation error in $H^2(\Omega)$
is only $O(h)$.

Our first contribution is the improved singular Zienkiewicz (ISZ)
element. Its modified bubbles
$\widetilde B_0,\widetilde B_1,\widetilde B_2$ of
Section~\ref{sec:improved} satisfy
$\widetilde B_0+\widetilde B_1+\widetilde B_2=b_T$, so that the shape
function space $\widetilde Z^s(T)$ they span together with $Z(T)$ contains
$P_3(T)$. The $12$~DOFs are unchanged, and the
interpolation error in $H^2(\Omega)$ becomes $O(h^2)$
(Theorem~\ref{thm:tri-interp}). The bubbles are still rational. Their
first derivatives are continuous and their second derivatives remain
bounded, although the limits at the vertices may depend on the direction of approach.

Our second contribution is the ISZ tetrahedron. The same
principle of taking for the trace on a facet a $C^1$-conforming element
of one dimension less leads, on a tetrahedron, to the Argyris element
on the faces, and hence to the values and the derivatives up to
order~$2$ at the vertices. Adding the rational bubbles of
Section~\ref{sec:tetra} gives a $C^1$-conforming element with
$64$~DOFs whose shape function space contains $P_5(T)$ and whose
interpolation error in $H^2(\Omega)$ is $O(h^4)$. The trace on each
face is quintic and that of the normal derivative quartic. Very recently,
Storn~\cite{Storn} takes for the trace on each face the singular Zienkiewicz triangle. His tetrahedron has $28$~DOFs, and the addition of four face bubbles gives a space
containing $P_3(T)$.

The question is then how to choose the bubbles on a $d$-simplex.
For the trace on a facet we use the Hu--Lin--Wu polynomial $C^1$
element~\cite{HuLinWu} in dimension $d-1$. The degree
required on the facet is therefore $k\ge 2^{d-1}+1$. The construction
of Theorem~\ref{thm:main} gives a $C^1$ element containing $P_k(T)$
for the same $k$, leaving $T$ undivided.
Starting in dimension~$4$, some of the polynomials which vanish on the boundary
are already seen by the derivatives at the vertices. We determine
which monomials are left and write each of them as a sum of at most
three bubbles. Each of the resulting bubbles has nonzero normal derivative
on at most one facet.

Our final contribution is the improved Guzm\'an--Neilan (IGN) pair
for the two-dimensional Stokes problem. IGN raises the order of
velocity convergence in $H^1$ from $1$ to $2$ while retaining the
$12$~velocity DOFs per triangle and the piecewise constant pressure
of the lowest-order Guzm\'an--Neilan pair~\cite{GuzmanNeilan}.
We use the ISZ triangle to approximate the stream function.
Since $P_3(T)\subset\widetilde Z^s(T)$, the local divergence-free
velocity space $\operatorname{curl}\widetilde Z^s(T)$ contains every
divergence-free quadratic vector field.
We prove that IGN is uniformly inf-sup stable and that the discrete
velocity is exactly divergence-free. The velocity error estimate
$|u-u_h|_{H^1(\Omega)}\le Ch^2|u|_{H^3(\Omega)}$ is pressure-robust (Theorem~\ref{thm:sterror}).

In Section~\ref{sec:triangles}, we obtain the ISZ triangle by modifying
the bubbles of the classical SZ element.
Section~\ref{sec:tetra} extends this construction to tetrahedra.
In Section~\ref{sec:construction}, we construct the ISZ element in
arbitrary dimension and prove unisolvence.
Section~\ref{sec:assembly} establishes $C^1$ conformity and gives
an interpolation error estimate.
Section~\ref{sec:stokes} is devoted to the Stokes problem in two dimensions.

\subsection{Notation}

Throughout this paper, $\Omega\subset\mathbb R^d$ is a bounded polyhedral Lipschitz
domain and $\{\mathcal T_h\}$ is a shape-regular family of triangulations of
$\Omega$. With $h_T:=\operatorname{diam}(T)$ and $\rho_T$ the diameter
of the largest ball contained in $T$, the ratio $h_T/\rho_T$ is
bounded independently of the triangulation, and we set
$h:=\max_{T\in\mathcal T_h}h_T$. The sets of vertices, edges and facets of $\mathcal T_h$
are denoted by $\mathcal V_h$, $\mathcal E_h$ and $\mathcal F_h$.

Given a triangle $T$ with vertices $a_0,a_1,a_2$, we denote by
$\lambda_0,\lambda_1,\lambda_2$ its barycentric coordinates, so that
$\lambda_j(a_k)=\delta_{jk}$ and $\lambda_0+\lambda_1+\lambda_2=1$.
Indices on a triangle are always taken modulo $3$. The edge opposite
to $a_j$ is $e_j:=[a_{j+1},a_{j+2}]$, its midpoint is $m_j$, and
$\nu_j$ is the unit normal to $e_j$ pointing out of $T$, so that
$\nabla\lambda_j=-|\nabla\lambda_j|\nu_j$. We set
\[
 b_T:=\lambda_0\lambda_1\lambda_2,\qquad b_j:=\lambda_{j+1}\lambda_{j+2},
\]
so that $b_T=\lambda_j b_j$ is the cubic bubble of $T$ and $b_j$ the
quadratic bubble of $e_j$.

For $m\ge0$, $H^m(\Omega)$ is the Sobolev space of order $m$, with
norm $\|\cdot\|_{H^m(\Omega)}$ and seminorm $|\cdot|_{H^m(\Omega)}$,
and $H_0^2(\Omega)$ is the closure of $C_0^\infty(\Omega)$ in
$H^2(\Omega)$. We denote by $(\cdot,\cdot)$ the $L^2(\Omega)$ inner
product and by $\langle\cdot,\cdot\rangle$ the duality pairing between
$H^{-2}(\Omega)$ and $H_0^2(\Omega)$.
For an integer $k\ge0$ and a set $D\subset\mathbb R^d$,
$P_k(D)$ denotes the space of the polynomials of degree at most $k$
on $D$, $C^k(\overline T)$ the space of the functions whose partial
derivatives of order at most $k$ extend continuously to $\overline T$,
and $D^2v$ the matrix of the second partial derivatives of $v$.
Finally, $C$ is a generic constant, independent of $h$ and of $T$,
whose value may change from one occurrence to another.

\section{Singular Zienkiewicz elements on triangles}\label{sec:triangles}
\subsection{The classical element}\label{sec:classical}

Throughout this section $T$ is a triangle of $\mathcal T_h$.

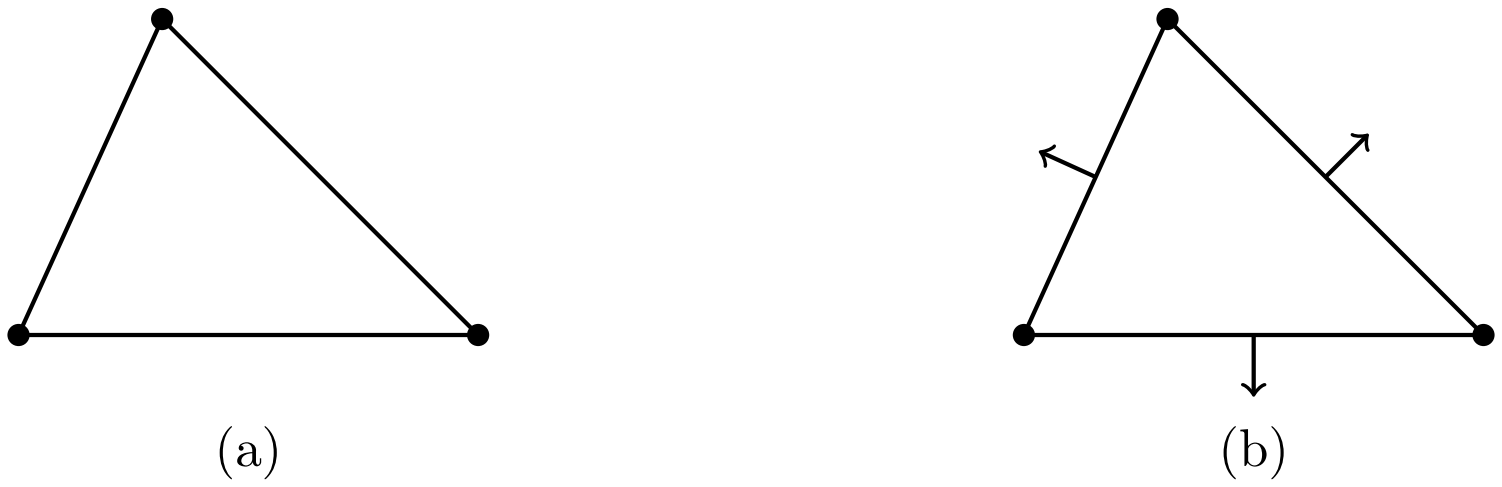
\begin{figure}[htb]
\centering
\begin{tikzpicture}[scale=.95,thick]
  \foreach \dx/\tag in {0/a,7.0/b}{
   \begin{scope}[xshift=\dx cm]
    \draw (0,0)--(3.2,0)--(1,2.2)--cycle;
    \foreach \p in {(0,0),(3.2,0),(1,2.2)} \fill \p circle(2.2pt);
    \node at (1.6,-.82) {(\tag)};
   \end{scope}}
  \draw[->] (8.6,0)--++(0,-.43);
  \draw[->] (7.5,1.1)--++(-.396,.18);
  \draw[->] (9.1,1.1)--++(.30,.30);
\end{tikzpicture}
\caption{DOFs of the two spaces. (a) $Z(T)$, the value and
the two first partial derivatives at each vertex, $9$ in all. (b)
$Z^s(T)$, the same $9$~DOFs together with the outward normal derivative
at the midpoint of each edge, indicated by the arrows, $12$ in all.}
\label{fig:nodes}
\end{figure}

\begin{definition}[Zienkiewicz space]
\begin{equation}\label{eq:Z}
 Z(T):=P_2(T)\oplus\operatorname{span}
 \{\lambda_j^2\lambda_{j+1}-\lambda_{j+1}^2\lambda_j:j=0,1,2\}.
\end{equation}
This is the space denoted $P_3''(T)$ in~\cite[\S\,2.2]{Ciarlet}.
It is the kernel in $P_3(T)$ of the linear functional
\[
 \psi(p):=6p(\bar a)-2\sum_{j=0}^2p(a_j)
    +\sum_{j=0}^2\nabla p(a_j)\cdot(a_j-\bar a),\qquad
 \bar a:=\tfrac13(a_0+a_1+a_2).
\]
It has dimension $9$, and every $p\in Z(T)$ is determined by its value
and its gradient at the three vertices (see Figure~\ref{fig:nodes}(a)).
\end{definition}

Indeed, the three cubic differences in~\eqref{eq:Z} are independent
modulo $P_2(T)$, as is seen by restriction to the three edges.
Substitution gives $\psi|_{Z(T)}=0$ and $\psi(b_T)=2/9$.
A cubic whose values and gradients vanish at the vertices vanishes
on every edge by Hermite interpolation, and hence is a multiple of
$b_T$. This proves the assertion.

\begin{definition}[Rational edge bubble]
For $j=0,1,2$ the rational edge bubble associated with $e_j$ is the
function defined, in the interior of $T$, by
\begin{equation}\label{eq:classical-b}
 B_j:=\frac{b_Tb_j}{(\lambda_j+\lambda_{j+1})(\lambda_j+\lambda_{j+2})}
\end{equation}
and extended by continuity at the two vertices $a_{j+1}$ and $a_{j+2}$,
where $B_j(a_{j+1})=B_j(a_{j+2})=0$. Up to the constant factor $4$,
these are the functions $q_j$ of~\cite[\S\,6.1.5]{Ciarlet}, namely
$q_j=4B_j$.
\end{definition}

\needspace{6\baselineskip}
\begin{lemma}\label{lem:classical}
Let $j\in\{0,1,2\}$. Then $B_j\in C^1(\overline T)$ and
\begin{enumerate}
\item $B_j|_{\partial T}=0$ and $\nabla B_j(a_k)=0$ for $k=0,1,2$,
\item $\nabla B_j|_{e_k}=0$ for $k\ne j$,
\item $\nabla B_j|_{e_j}=-|\nabla\lambda_j|b_j\nu_j$. In particular
$\partial_{\nu_j}B_j(m_j)=-\tfrac14|\nabla\lambda_j|\ne0$.
\end{enumerate}
\end{lemma}
\begin{proof}
These are direct computations on the reference triangle. The same
identities are established in~\cite[Lemma~2.3]{DieningStornTscherpel}
and~\cite[(6.1.37)--(6.1.41)]{Ciarlet}.
\end{proof}

\begin{definition}[Singular Zienkiewicz element]
The shape function space of the SZ element is
\begin{equation}\label{eq:classicspace}
 Z^s(T):=Z(T)\oplus\operatorname{span}\{B_0,B_1,B_2\},
 \qquad \dim Z^s(T)=12,
\end{equation}
with the set of DOFs
\begin{equation}\label{eq:tri-nodes}
 \Sigma_T:=\{p(a_j),\nabla p(a_j),\partial_{\nu_j}p(m_j):j=0,1,2\}.
\end{equation}
The DOFs are shown in Figure~\ref{fig:nodes}(b).
\end{definition}

\begin{theorem}\label{thm:classic}
The set $\Sigma_T$ is $Z^s(T)$-unisolvent, and
$Z^s(T)\subset C^1(\overline T)\cap H^2(T)$.
\end{theorem}
Both assertions are~\cite[Thm.~6.1.4]{Ciarlet}. In the present notation
unisolvence follows at once from Lemma~\ref{lem:classical}. The bubbles
vanish, together with their gradients, at the vertices, and
$\partial_{\nu_k}B_j(m_k)=0$ for $j\ne k$. Since $P_2(T)\subset Z^s(T)$,
the family is almost affine with $k=2$~\cite[Thm.~6.1.5]{Ciarlet}
and the interpolation error is only $O(h)$ in $H^2$, one order less
than a cubic element containing $P_3(T)$ would give, the obstruction
being the missing bubble $b_T$.

\begin{definition}[Global space]\label{def:classicglobal}
The space $X_h^s$ consists of the functions $v$ whose restriction to
every $T\in\mathcal T_h$ belongs to $Z^s(T)$ and whose restrictions to two
neighbouring triangles agree, together with their gradients, on the
common edge. Its DOFs are the value and the two first
partial derivatives at each vertex, and the normal derivative at the
midpoint of each edge, the unit normal of an edge being fixed once
and for all.
\end{definition}

\begin{theorem}
The global DOFs of Definition~\ref{def:classicglobal}
are unisolvent on $X_h^s$. Consequently
\[
 \dim X_h^s=3|\mathcal V_h|+|\mathcal E_h|,\qquad
 X_h^s\subset C^1(\overline\Omega)\cap H^2(\Omega).
\]
\end{theorem}
Unisolvence follows from Theorem~\ref{thm:classic}, the global DOFs
being the local ones attached to the vertices and to the
edges, counted once. Conformity follows because the global DOFs
determine both traces on each edge. The value and tangential derivative
at each endpoint determine the cubic trace of $v$. The vertex gradients
give $\partial_\nu v$ at both endpoints, and the midpoint DOF supplies
the third interpolation condition for this quadratic trace.

\begin{remark}
The rational bubbles belong to $C^1(\overline T)$ and have bounded
second derivatives. At the endpoints $a_{j+1}$ and $a_{j+2}$ of $e_j$,
the limits of these derivatives depend on the direction of approach,
hence the adjective \emph{singular}.
\end{remark}

\subsection{Modification of the bubbles}\label{sec:improved}

The space $Z^s(T)$ of Section~\ref{sec:classical} contains $P_2(T)$
but not $P_3(T)$. More precisely, $Z(T)=P_3''(T)$ is the hyperplane
of $P_3(T)$ complementary to the bubble $b_T=\lambda_0\lambda_1\lambda_2$,
and $b_T\notin Z^s(T)$.

The natural question is whether the bubbles can be modified, without
adding DOFs, so that a linear combination of them
reproduces $b_T$.

The difficulty is visible in~\eqref{eq:classical-b}. The three
denominators are different, so that
\[
 \sum_{j=0}^2 B_j=b_T\left(
 \frac{b_0}{(\lambda_0+\lambda_1)(\lambda_0+\lambda_2)}
 +\frac{b_1}{(\lambda_1+\lambda_2)(\lambda_1+\lambda_0)}
 +\frac{b_2}{(\lambda_2+\lambda_0)(\lambda_2+\lambda_1)}\right).
\]
Expanding each of them, however, one finds
\[
 (\lambda_j+\lambda_{j+1})(\lambda_j+\lambda_{j+2})=\lambda_j^2+\sigma,
 \qquad \sigma:=b_0+b_1+b_2=\lambda_0\lambda_1+\lambda_1\lambda_2+
 \lambda_2\lambda_0 ,
\]
so that the three denominators differ only by the square $\lambda_j^2$.
This suggests deleting that square, that is, using $\sigma$ as a common
denominator.

The function $\sigma$ is positive in the interior of $T$ and, on $e_k$,
reduces to $b_k$, the other two terms vanishing there. The modified
bubbles are
\begin{equation}\label{eq:triangle-intro}
 \widetilde B_j:=\frac{b_Tb_j}{\sigma},\qquad j=0,1,2,
\end{equation}
and they satisfy
\begin{equation}\label{eq:tri-sum}
 \widetilde B_0+\widetilde B_1+\widetilde B_2
 =\frac{b_T(b_0+b_1+b_2)}{\sigma}=b_T .
\end{equation}
Thus the missing cubic direction is recovered without any additional
DOF. This also proves that $b_T\notin Z^s(T)$. Indeed, the vertex
interpolation conditions would force the $Z(T)$ component of $b_T$
to vanish, and the midpoint conditions would force the coefficient
of each $B_j$ to be one. But $B_j<\widetilde B_j$ in the interior of $T$.

\subsection{The improved element}

\begin{definition}[Improved singular Zienkiewicz element]
The shape function space of the ISZ element is
\begin{equation}\label{eq:tri-space}
 \begin{aligned}
 \widetilde Z^s(T)&:=Z(T)\oplus
     \operatorname{span}\{\widetilde B_0,\widetilde B_1,\widetilde B_2\}\\
 &=P_2(T)\oplus\operatorname{span}
   \{\lambda_i\lambda_j(\lambda_i-\lambda_j):0\le i<j\le2\}\\
 &\hspace{1.5em}\oplus\operatorname{span}
          \{\widetilde B_0,\widetilde B_1,\widetilde B_2\},
 \end{aligned}
\end{equation}
with $\widetilde B_j$ as in~\eqref{eq:triangle-intro}.
By~\eqref{eq:tri-sum} the space contains $P_3(T)$. Its DOFs are
the $12$~functionals of~\eqref{eq:tri-nodes},
\[
 \widetilde\Sigma_T:=\{p(a_j),\nabla p(a_j),
         \partial_{\nu_j}p(m_j):j=0,1,2\},
\]
at the nodes of Figure~\ref{fig:nodes}(b). Thus the SZ and ISZ elements
differ only in their bubble functions.
\end{definition}

\begin{theorem}[Smoothness]\label{thm:tri-smooth}
Each $\widetilde B_j$ belongs to $C^1(\overline T)\cap W^{2,\infty}(T)$.
On the reference triangle, near any vertex $a_k$,
\[
 |D^m\widetilde B_j(x)|\le C|x-a_k|^{2-m},\qquad 0\le m\le2.
\]
For $j\ne k$ the limit of the Hessian along a ray to $a_k$ depends
on its direction.
\end{theorem}
\begin{proof}
On the reference triangle let $\xi,\eta$ be the two barycentric
coordinates vanishing at $a_k$. Then $s=\xi+\eta$ is comparable to
$|x-a_k|$ and $\sigma=(1-s)s+\xi\eta$. Near $a_k$ the numerator
$b_Tb_j$ vanishes to order at least~$3$ and
$|D^m(1/\sigma)|\le Cs^{-1-m}$ for $0\le m\le2$. The product rule
gives the estimate. Thus the bubbles and their gradients extend by
zero at the vertices. Affine pullback gives the stated regularity on $T$.

For $j\ne k$ take $\xi=\lambda_j$. Differentiating
$\widetilde B_j=\xi\eta^2(1-s)^2/\sigma$ twice gives
$\partial_\xi^2\widetilde B_j=-2(\eta/s)^3+O(s)$.
\end{proof}

\begin{lemma}\label{lem:tri-b}
On $\partial T$, the modified bubbles $\widetilde B_j$ and the
classical bubbles $B_j$ have the same values and gradients.
\end{lemma}
\begin{proof}
By~\eqref{eq:classical-b} and~\eqref{eq:triangle-intro},
\[
 \widetilde B_j-B_j=\frac{\lambda_j b_T^2}{\sigma(\sigma+\lambda_j^2)} .
\]
The denominator is positive in the relative interior of each edge,
where $b_T^2$ has a double zero. The assertion follows at the vertices
by continuity.
\end{proof}

\begin{theorem}\label{thm:tri-uni}
The $12$~functionals of~\eqref{eq:tri-nodes} are
$\widetilde Z^s(T)$-unisolvent.
\end{theorem}
\begin{proof}
By Lemma~\ref{lem:tri-b}, replacing $B_j$ by $\widetilde B_j$
leaves the matrix of the $12$~functionals unchanged.
The result follows from Theorem~\ref{thm:classic}.
\end{proof}

\subsection{The global space and the approximation order}

\begin{definition}[Global space]
The space $\widetilde X_h$ consists of the functions whose restriction
to every $T\in\mathcal T_h$ belongs to $\widetilde Z^s(T)$, and whose restrictions
to two neighbouring triangles agree, together with their gradients,
on the common edge. Its DOFs are those of
Definition~\ref{def:classicglobal}.
\end{definition}
\begin{theorem}\label{thm:tri-global}
The global DOFs are unisolvent on $\widetilde X_h$, and
\[
 \dim\widetilde X_h=3|\mathcal V_h|+|\mathcal E_h|,\qquad
 \widetilde X_h\subset C^1(\overline\Omega)\cap H^2(\Omega).
\]
\end{theorem}
\begin{proof}
The local interpolant is unique by Theorem~\ref{thm:tri-uni}.
For the same interpolation conditions, the improved and classical
elements give identical traces of the function and its normal
derivative by Lemma~\ref{lem:tri-b}. Thus the local interpolants agree
to first order across each edge, with $3$~DOFs per vertex and $1$~per edge.
\end{proof}

\begin{remark}[Affine covariance]\label{rem:affine}
Let $\Pi_T$ denote the local ISZ interpolant. Affine maps need not
preserve normal directions. Following~\cite[(6.1.42) and the proof of
Thm.~6.1.5]{Ciarlet}, we define an auxiliary interpolant $\Lambda_T$
by replacing each normal derivative $\partial_{\nu_i}p(m_i)$
in~\eqref{eq:tri-nodes} by the derivative $Dp(m_i)(a_i-m_i)$
along the median. The vertex DOFs
determine the cubic edge trace and hence its tangential derivative.
Since $(a_i-m_i)\cdot\nu_i\ne0$, the modified DOFs are unisolvent.
The median vectors transform affinely, so the auxiliary elements
form an affine family.
\end{remark}

\begin{theorem}[Interpolation error]\label{thm:tri-interp}
The interpolant $\Pi_h$ into $\widetilde X_h$ satisfies
\[
 |v-\Pi_h v|_{H^2(\Omega)}\le Ch^2|v|_{H^4(\Omega)}
 \qquad (v\in H^4(\Omega)).
\]
\end{theorem}
\begin{proof}
The two interpolants in Remark~\ref{rem:affine} agree at the vertices
together with their gradients. Thus $w=\Pi_Tv-\Lambda_Tv$ vanishes
on each edge, giving
$Dw(m_i)(a_i-m_i)=((a_i-m_i)\cdot\nu_i)\partial_{\nu_i}(v-\Lambda_Tv)(m_i)$.
Scaling the associated basis functions as in~\cite[(6.1.32)--(6.1.36)]{Ciarlet}
and applying~\cite[Thm.~3.1.6]{Ciarlet} to $\Lambda_T$ give
\[
 |v-\Pi_Tv|_{H^2(T)}
 \le |v-\Lambda_Tv|_{H^2(T)}+C|v-\Lambda_Tv|_{W^{1,\infty}(T)}
 \le Ch_T^2|v|_{H^4(T)}.
\]
Here we used $P_3(T)\subset\widetilde Z^s(T)\subset C^1(\overline T)\cap H^2(T)$.
Squaring and summing proves the assertion.
\end{proof}

\medskip
\noindent\textit{Clamped plate.}
We solve $\Delta^2w=f$ on $\Omega=(0,1)^2$ with $w=\partial_\nu w=0$
on $\partial\Omega$ and exact solution $w=x^2(1-x)^2y^2(1-y)^2$.
We bisect each square of a uniform $N\times N$ grid along the diagonal
of negative slope, so that $h=\sqrt{2}/N$. We integrate over each of
the six barycentric subtriangles using a Duffy map based at its original
vertex and a $12\times12$ Gauss--Legendre rule.

\begin{figure}[!htb]
\centering
\includegraphics[width=0.87\linewidth]{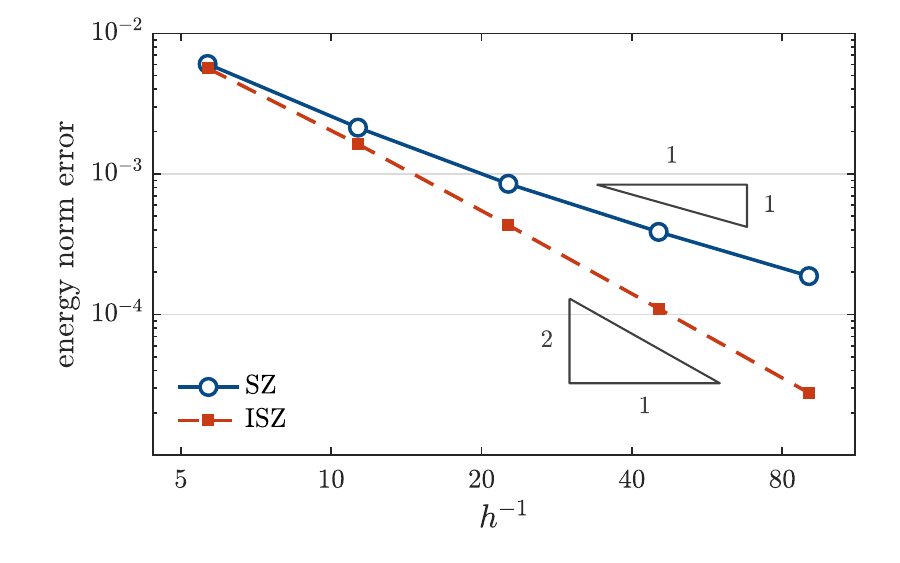}
\caption{Energy norm errors for the clamped plate.}
\label{fig:plate}
\end{figure}

\needspace{25\baselineskip}
Figure~\ref{fig:plate} compares the errors
$\|D^2(w-w_h)\|_{L^2(\Omega)}$ for $N=8,16,32,64,128$.
With the same $12$~DOFs, the SZ and ISZ elements
attain rates of $1.04$ and $1.99$, respectively, on the last refinement.

\section{The ISZ element on tetrahedra}\label{sec:tetra}
\subsection{Motivation}

In Section~\ref{sec:triangles} the trace of a function in
$\widetilde Z^s(T)$ on an edge is a cubic determined by the value
and tangential derivative at each endpoint. These $4$~DOFs of the
cubic Hermite element are shared by the adjacent triangles, so the
two traces agree.

The general principle is to take for the trace of a $C^1$-conforming
element on a facet a $C^1$-conforming element of one dimension less,
whose DOFs are among those shared by the two elements
adjacent to the facet. In two dimensions the facet is an edge, and the
facet element is the cubic Hermite element. In three dimensions the
facet is a triangle, and the natural candidate is the Argyris element.

We therefore prescribe, at every vertex of the tetrahedron, the value
and the derivatives up to order~$2$, and at the midpoint of every edge
the two normal derivatives. Restricted to a face, these give exactly
the $21$~DOFs of the Argyris element for $P_5$,
namely the value, the two first and the three second derivatives at
each vertex, and the in-plane normal derivative at each edge midpoint.
The value traces are therefore quintic and we seek quartic
normal-derivative traces.

Let $T$ have vertices $a_1,\ldots,a_4$ and barycentric coordinates
$\lambda_1,\ldots,\lambda_4$. We write $f_i$ for the face opposite
$a_i$, $e_{ij}$ for the edge $a_i a_j$, $m_{ij}$ for its midpoint,
$b_T:=\lambda_1\lambda_2\lambda_3\lambda_4$ and
$b_i:=\prod_{j\ne i}\lambda_j$.
The preceding functionals vanish identically on the four-dimensional
space
\[
 W(T):=\operatorname{span}\{b_T\lambda_1,b_T\lambda_2,
                             b_T\lambda_3,b_T\lambda_4\}.
\]
The space to be retained is a complement of $W(T)$ in $P_5(T)$,
namely the reduced space $V_{\mathrm p}(T)=V_0\oplus V_1\oplus
V_2\oplus V_3$ of Definition~\ref{def:tetpoly}, of dimension $52$.
Thus
\[
 P_5(T)=V_0\oplus V_1\oplus V_2\oplus V_3\oplus W(T),
\]
in the same way as $P_3(T)=Z(T)\oplus\operatorname{span}\{b_T\}$
in two dimensions, where the deleted space is one-dimensional and is
spanned by the bubble itself.

To recover $P_5(T)$ without adding polynomial DOFs we
add rational face bubbles, following Section~\ref{sec:improved}. Put
$\sigma:=\sum_{i<j<k}\lambda_i\lambda_j\lambda_k$, which on the face
$f_i$ reduces to $b_i$, the product of the three barycentric coordinates
of that face. The missing directions being $b_T\lambda_j$, their
products with $\sigma$ are the numerators of degree~$8$ from which the
bubbles are built. Distributing the term $b_T^2$ evenly over the three
faces meeting at $a_j$ gives
\begin{equation}\label{eq:tetb}
 \widetilde B_{ij}:=
 \frac{\lambda_i\lambda_j^3\lambda_k^2\lambda_\ell^2+\tfrac13 b_T^2}{\sigma},
 \qquad \{i,j,k,\ell\}=\{1,2,3,4\}.
\end{equation}
These functions satisfy
\begin{equation}\label{eq:tetsum}
 \sum_{i\ne j}\widetilde B_{ij}=b_T\lambda_j .
\end{equation}
The four missing directions are thus recovered as sums of face bubbles.

\subsection{The element}

\begin{definition}[Degrees of freedom]\label{def:tetdata}
The DOFs are the following $64$ functionals.
\begin{enumerate}
\item At each vertex $a_i$, the value $v(a_i)$ and the three first
      derivatives $\partial_j v(a_i)$.
\item At each vertex $a_i$, the six second derivatives
      $\partial_{jk}^2 v(a_i)$, $j\le k$.
\item At the midpoint $m_{ij}$ of each edge, the derivative in each of
      two fixed orthonormal directions perpendicular to $e_{ij}$.
\item The $12$~functionals
\[
 \phi_{ij}(v):=\int_{f_i}\partial_{\nu_i}v\,\lambda_j\,ds,
 \qquad j\in\{1,2,3,4\}\setminus\{i\},
\]
      carried by the face bubbles. Here $\nu_i$ is a unit normal to $f_i$.
\end{enumerate}
Groups (i)--(iii) determine the $21$~Argyris DOFs on each
of the four faces. Since the faces share vertex and edge DOFs,
these groups comprise $16+24+12=52$ functionals. Group (iv) adds $12$.
\end{definition}

\begin{definition}[The polynomial space]\label{def:tetpoly}
The polynomial space is the direct sum
$V_{\mathrm p}(T):=V_0\oplus V_1\oplus V_2\oplus V_3$ of the four spaces
\begin{align}
 V_0&=\operatorname{span}\{\lambda_i:1\le i\le4\},\\
 V_1&=\bigoplus_{i<j}\operatorname{span}
        \{\lambda_i\lambda_j,\lambda_i\lambda_j(\lambda_i-\lambda_j)\},\\
 V_2&=\bigoplus_{p=1}^4\lambda_p^3\operatorname{span}
        \{\lambda_q\lambda_r:q,r\ne p,\ q\le r\},\\
 V_3&=\bigoplus_{i<j}\operatorname{span}
        \{\lambda_i^2\lambda_j^2\lambda_k:k\notin\{i,j\}\},
\end{align}
of dimensions $4$, $12$, $24$ and $12$.
\end{definition}

\begin{definition}[Shape function space]
Define
\begin{equation}\label{eq:tetspace}
 V(T):=V_{\mathrm p}(T)\oplus\operatorname{span}
       \{\widetilde B_{ij}:1\le i,j\le4,\ i\ne j\},
\end{equation}
where the $12$~bubbles $\widetilde B_{ij}$ are those
of~\eqref{eq:tetb}. Thus $\dim V(T)=64$.
\end{definition}

The moment functionals of (iv) are modelled on the DOFs
of~\cite{HuLinWu}. Two lemmas are needed. The first says that the
polynomial part is determined by the functionals (i)--(iii), the second
that the bubbles are seen only by the $12$~functionals (iv).
The theorem is then a block-triangular statement.

\begin{lemma}[Unisolvence on the polynomial part]\label{lem:tetpoly}
The functionals (i)--(iii) are unisolvent on $V_{\mathrm p}(T)$, and
$P_5(T)=V_{\mathrm p}(T)\oplus W(T)$.
\end{lemma}
\begin{proof}
The functions in $V_j$ vanish to order at least $j$ at each vertex
for $j=1,2,3$. Hence the matrix of the $52$
functionals is block lower triangular, the diagonal blocks being those
of $V_0$ on the values, of $V_1$ on the first derivatives, of $V_2$
on the second derivatives, and of $V_3$ on the edge functionals (iii).

These blocks are nonsingular. The block of $V_0$ is the identity.
At each vertex use the three incident edge directions for the first
derivatives. On $e_{ij}$, differentiation along $a_j-a_i$ at the
two endpoints gives the matrix
$\left(\begin{smallmatrix}1&1\\-1&1\end{smallmatrix}\right)$
on $\lambda_i\lambda_j$ and $\lambda_i\lambda_j(\lambda_i-\lambda_j)$.
At $a_p$ the three $\lambda_q$, $q\ne p$,
are local coordinates, and the six quadratic terms of the corresponding
summand of $V_2$ are precisely the six quadratic monomials in these
coordinates. At $m_{ij}$ the only nonzero gradients from $V_3$ are
$\nabla\lambda_k/16$ and $\nabla\lambda_\ell/16$, where $k,\ell$
are the two remaining indices. They form a basis of the plane
perpendicular to $e_{ij}$. This proves unisolvence on $V_{\mathrm p}(T)$.
All $52$ functionals vanish on $W(T)$ and $52+4=\dim P_5(T)$.
\end{proof}

\begin{lemma}[The bubbles]\label{lem:tetb}
Let $i\ne j$. Then $\widetilde B_{ij}$ vanishes, together with all
its derivatives of order at most~$2$, at every vertex of $T$. It
vanishes on $\partial T$ and
\[
 \nabla\widetilde B_{ij}|_{f_i}=b_i\lambda_j\nabla\lambda_i,
 \qquad \nabla\widetilde B_{ij}|_{f_k}=0\quad(k\ne i).
\]
The $12\times12$ matrix $(\phi_{ij}(\widetilde B_{k\ell}))$ is
block diagonal, with one $3\times3$ block per face, and each block
is nonsingular.
\end{lemma}
\begin{proof}
The vertex estimates are given in Theorem~\ref{thm:tetsmooth}. On the
relative interior of $f_i$ one has $\lambda_i=0$ and $\sigma=b_i$. Differentiating
the factor $\lambda_i$ gives $b_i\lambda_j\nabla\lambda_i$. On every
other face the numerator has a double zero. At the midpoint of an edge
of $f_i$ one of the factors of $b_i$ vanishes. The block of the face
$f_i$ has entries
\[
 (\partial_{\nu_i}\lambda_i)\int_{f_i} b_i\lambda_\ell\lambda_j\,ds,
 \qquad j,\ell\ne i.
\]
Apart from the nonzero constant this is the weighted mass matrix of
the three barycentric coordinates of the face, with positive weight
in its relative interior.
\end{proof}

\begin{theorem}[Unisolvence]\label{thm:tetuni}
The functionals of Definition~\ref{def:tetdata} are $V(T)$-unisolvent
and $P_5(T)\subset V(T)$.
\end{theorem}
\begin{proof}
By Lemma~\ref{lem:tetb} the functionals (i)--(iii) vanish on the
bubbles, so that the matrix of the $64$ functionals, ordered with those
of (i)--(iii) first, is block lower triangular. By Lemma~\ref{lem:tetpoly}
its $52\times52$ block is nonsingular, and by Lemma~\ref{lem:tetb}
its $12\times12$ block is. Finally~\eqref{eq:tetsum} gives
$W(T)\subset V(T)$.
\end{proof}

\begin{theorem}[Smoothness of the bubbles]\label{thm:tetsmooth}
Each $\widetilde B_{ij}$ belongs to $C^1(\overline T)\cap W^{2,\infty}(T)$.
On the reference tetrahedron, for every edge $e$ and vertex $a$,
\[
 |D^m\widetilde B_{ij}(x)|
 \le C\min\{\operatorname{dist}(x,e)^{2-m},\,|x-a|^{3-m}\},
 \qquad 0\le m\le2.
\]
\end{theorem}
\begin{proof}
After relabelling the vertices, apply Lemma~\ref{lem:sz-reg} to~\eqref{eq:sz-split} with
$\lambda^\alpha=b_T\lambda_j$ and $S_\alpha=\{1,2,3,4\}\setminus\{j\}$.
On the reference tetrahedron $t_J$ is comparable to the distance to
$G_J$. In~\eqref{eq:sz-decay}, $\alpha(J)\ge2$ for an edge and
$\alpha(J)\ge3$ for a vertex.
\end{proof}

\subsection{The global space and the approximation order}

\begin{definition}[Global space]
Let $\mathcal T_h$ be a shape-regular triangulation of $\Omega$ into tetrahedra.
We choose two perpendicular unit normals to each edge and one unit
normal to each face, once and for all. The space $X_h$ consists of
the functions whose restriction to every $T\in\mathcal T_h$ belongs to $V(T)$
and whose restrictions give the same values for the DOFs of
Definition~\ref{def:tetdata} on each common vertex, edge and face.
\end{definition}

\begin{theorem}[Conformity]\label{thm:tetconf}
The global DOFs are unisolvent on $X_h$, and
\[
 X_h\subset C^1(\overline\Omega)\cap H^2(\Omega),\qquad
 \dim X_h=10|\mathcal V_h|+2|\mathcal E_h|+3|\mathcal F_h|.
\]
\end{theorem}
\begin{proof}
On a face $f$ the trace of $v$ is the Argyris element of $f$, whose
$21$~DOFs are the values, the first and the second
derivatives at the three vertices and the normal derivatives in the
plane of $f$ at the midpoints of the three edges. The trace of
$\partial_\nu v$ belongs to $P_4(f)$. A unisolvent set of DOFs for
this trace consists of the values and tangential gradients of
$\partial_\nu v$ at the three vertices, the values of
$\partial_\nu v$ at the midpoints of the three edges, and the
$3$~moments $\phi_{ij}$ against $P_1(f)$. Both midpoint derivatives
are linear combinations of the $2$~edge DOFs.

Under homogeneous interpolation conditions, the restriction of the
quartic to each edge has double zeros at the endpoints and a zero
at the midpoint, so it vanishes identically. The quartic is then
the product of the cubic bubble of $f$ by a linear function, and the
vanishing of the $3$~moments forces that function to be zero.
Both traces therefore depend only on DOFs shared by the two tetrahedra
adjacent to $f$, so that $v$ and $\partial_\nu v$ are continuous across
$f$. Unisolvence follows from Theorem~\ref{thm:tetuni}. Counting each
DOF once gives $10$~per vertex, $2$~per edge and $3$~per face, before
boundary conditions are imposed.
\end{proof}

\begin{theorem}[Interpolation]\label{thm:tetinter}
The interpolant $\Pi_h$ into $X_h$ satisfies
\[
 |v-\Pi_hv|_{H^2(\Omega)}\le Ch^4|v|_{H^6(\Omega)}
 \qquad (v\in H^6(\Omega)).
\]
\end{theorem}
The proof of Theorem \ref{thm:tetinter} is a special case of 
Theorem~\ref{thm:sz-global} with $d=3$ and $k=5$.

\section{The ISZ element in arbitrary dimension}\label{sec:construction}
\subsection{Motivation}

On the triangle we split the cubic bubble $b_T$, and on the
tetrahedron the four quintics $b_T\lambda_j$. In either case these
are all the barycentric monomials of the prescribed degree which
vanish on the boundary. On a four-simplex some of these monomials
are needed to satisfy the interpolation conditions at the vertices.

Let $T$ have vertices $a_0,\ldots,a_4$ and barycentric coordinates
$\lambda_0,\ldots,\lambda_4$. For the trace on each tetrahedral
facet we take the polynomial $C^1$ element of degree~$9$~\cite{HuLinWu}.
As in Section~\ref{sec:tetra}, we prescribe at each vertex of $T$
the value and all derivatives up to the order used on the facets,
in this case $4$. Once the boundary values are given, a polynomial in
$P_9(T)$ is determined up to a term in $b_TP_4(T)$, where
$b_T=\lambda_0\cdots\lambda_4$. Consider
\[
 b_T\lambda_0^4=\lambda_0^5\lambda_1\lambda_2\lambda_3\lambda_4 .
\]
In the local coordinates $\lambda_1,\ldots,\lambda_4$ at $a_0$ its
mixed fourth derivative, once in each variable, is $1$. Thus of the
$\binom84=70$ barycentric monomials of degree~$9$ in $b_TP_4(T)$,
$5$, namely $b_T\lambda_i^4$, are already accounted for by the
vertex DOFs. The other $65$ vanish to order at least~$5$ at every
vertex, $3$ on every edge and $2$ on every triangle.

In general we have to examine the order of vanishing on each face.
Let $T=\operatorname{conv}\{a_0,\ldots,a_d\}$ be a $d$-simplex,
$d\ge2$, and let $k\ge2^{d-1}+1$. A face of codimension $s\ge2$ in
$T$ has codimension $s-1$ in any facet containing it. Thus the
polynomial $C^1$ element on the facet requires derivatives through
order $2^{s-2}$ there~\cite{HuLinWu}. We put
\begin{equation}\label{eq:sz-degree}
 r_1=0,\qquad r_s=2^{s-2}\quad(2\le s\le d),
\end{equation}
leaving the normal derivatives on the facets for separate consideration.

Write $I=\{0,\ldots,d\}$ and, for $J\subsetneq I$, set
\[
 G_J=\{x\in T:\lambda_j(x)=0\ \text{for }j\in J\},\qquad
 F_i=G_{\{i\}},\qquad
 b_T=\prod_{i\in I}\lambda_i,\quad b_i=\prod_{j\ne i}\lambda_j .
\]
Thus $G_\varnothing=T$ and $G_J$ has codimension $|J|$. Put
$\mathcal L_k=\{\alpha\in\mathbb N_0^I:|\alpha|=k\}$. By homogenisation
the monomials $\lambda^\alpha$, $\alpha\in\mathcal L_k$, form a
basis of $P_k(T)$. The order of vanishing of $\lambda^\alpha$
on the relative interior of $G_J$ is $\alpha(J):=\sum_{j\in J}\alpha_j$.

\subsection{Splitting the polynomial bubbles}

The monomials which vanish together with the prescribed derivatives
on all proper faces are therefore indexed by
\begin{equation}\label{eq:sz-residual}
 \mathcal A=\{\alpha\in\mathcal L_k:
      \alpha(J)>r_{|J|}\ \text{for every }\varnothing\ne J\subsetneq I\}.
\end{equation}
For $\alpha\in\mathcal A$ all entries are positive. Thus the normal
derivative of $\lambda^\alpha$ can be nonzero only on the facets
$F_i$ with $\alpha_i=1$. Put
\[
 S_\alpha=\{i\in I:\alpha_i=1\},\qquad
 \mathcal C=\{\alpha\in\mathcal A:S_\alpha=\varnothing\}.
\]
For $\alpha\in\mathcal C$ we keep $\lambda^\alpha$ as a cell bubble,
since it is divisible by $b_T^2$. Otherwise we wish to separate the
normal derivatives, one bubble for each $i\in S_\alpha$.

As on the tetrahedron, put $\sigma=\sum_{j\in I}b_j$ and write
\[
 \lambda^\alpha=\sum_{j\in I}\frac{\lambda^\alpha b_j}{\sigma}.
\]
On the relative interior of $F_i$ the denominator reduces to $b_i$,
so that the $i$th summand has the same normal derivative there as
$\lambda^\alpha$. For $j\notin S_\alpha$ the numerator
$\lambda^\alpha b_j$ is divisible by $b_T^2$. We may therefore
distribute these summands equally among the others without changing
any normal derivative. For $b_T\lambda_j$ on the tetrahedron the
only such numerator was $b_T^2$, divided equally among the three
faces meeting at $a_j$ in~\eqref{eq:tetb}.

\begin{definition}[Rational bubbles]\label{def:sz-bubble}
For $\alpha\in\mathcal A\setminus\mathcal C$ and $i\in S_\alpha$, let
\begin{equation}\label{eq:sz-split}
 B_{\alpha i}=\lambda^\alpha
    \frac{b_i+|S_\alpha|^{-1}\displaystyle\sum_{j\notin S_\alpha}b_j}
         {\sigma}
\end{equation}
in the interior of $T$, and $B_{\alpha i}=0$ on $\partial T$.
\end{definition}

By construction,
\begin{equation}\label{eq:sz-sum}
  \sum_{i\in S_\alpha} B_{\alpha i}=\lambda^\alpha .
\end{equation}
For instance, on the four-simplex, $\alpha=(1,1,1,2,4)$ gives
\[
 B_{\alpha i}=\lambda^\alpha
     \frac{b_i+(b_3+b_4)/3}{\sigma},\qquad i=0,1,2.
\]
In fact three summands always suffice. Four unit entries would give
$\alpha(J)=4=r_4$ on their index set if $d\ge4$, contrary
to~\eqref{eq:sz-residual}. On a tetrahedron they would give $k=4$,
and on a triangle there are only three entries. For $|S_\alpha|=1$
the bubble is the monomial itself.

\begin{definition}[Shape function space]\label{def:sz-space}
Define
\begin{equation}\label{eq:sz-local}
 \begin{aligned}
 V_{\mathrm p}(T)&=\operatorname{span}\{\lambda^\alpha:
                         \alpha\in\mathcal L_k\setminus\mathcal A\},\\
 U(T)&=\operatorname{span}\{\lambda^\alpha:\alpha\in\mathcal C\},\\
 R_i(T)&=\operatorname{span}\{B_{\alpha i}:
                  \alpha\in\mathcal A,\ i\in S_\alpha\},\\
 V_k(T)&=V_{\mathrm p}(T)+\sum_{i\in I}R_i(T)+U(T).
 \end{aligned}
\end{equation}
\end{definition}
Equation~\eqref{eq:sz-sum} gives $P_k(T)\subset V_k(T)$.
Unisolvence will show that the sums in~\eqref{eq:sz-local} are direct.

\subsection{Regularity and traces of the bubbles}

Write $e_i$ for the $i$th unit multi-index and $t_J=\sum_{j\in J}\lambda_j$.

\begin{lemma}\label{lem:sz-reg}
Each $B_{\alpha i}$ belongs to $C^1(\overline T)\cap W^{2,\infty}(T)$ and
\begin{equation}\label{eq:sz-gradient}
 \nabla B_{\alpha i}|_{F_j}=
 \begin{cases}
    (\lambda^{\alpha-e_i}|_{F_i})\nabla\lambda_i,&j=i,\\
    0,&j\ne i.
 \end{cases}
\end{equation}
For $J\subsetneq I$ of cardinality $s\ge2$ and $x$ in the interior of $T$,
\begin{equation}\label{eq:sz-decay}
 h_T^m |D^m B_{\alpha i}(x)|
   \le C t_J(x)^{\alpha(J)-m}
   \le C t_J(x)^{r_s+1-m},\qquad 0\le m\le2.
\end{equation}
\end{lemma}

\begin{proof}
On the relative interior of $F_j$ we have $\sigma=b_j$. For $j=i$
differentiation of the single factor $\lambda_i$ gives
\eqref{eq:sz-gradient}. For $j\ne i$ the numerator $\sigma B_{\alpha i}$
is divisible by $\lambda_j^2$.

On the reference simplex let $\lambda_p\le\lambda_q$ be the two
smallest barycentric coordinates at $x$. Dividing by $b_p$ gives
\[
 \frac{b_j}{\sigma}=\frac{z_j}{1+\sum_{\ell\ne p}z_\ell},
 \qquad z_p=1,\qquad z_\ell=\frac{\lambda_p}{\lambda_\ell}
 \quad(\ell\ne p).
\]
With $p$ fixed we have $|D^a z_\ell(x)|\le C\lambda_q^{-a}$ for
$a\le2$, since $\lambda_\ell\ge\lambda_q$ for $\ell\ne p$. The
denominator is at least one, so the same bound holds for $D^a(b_j/\sigma)$.

Now $\lambda^\alpha$ contains both $\lambda_p$ and $\lambda_q$.
If $a$ of the $m$ differentiations fall on $b_j/\sigma$, at least
$2-(m-a)\ge a$ of these two factors are left to absorb $\lambda_q^{-a}$.
This uses at most $m$ factors in all, leaving at least $\alpha(J)-m$
factors bounded by $t_J$. Scaling back to $T$ gives~\eqref{eq:sz-decay}
with $C$ uniform on a shape-regular family. Since $\alpha(J)\ge2$,
the Hessian is bounded and the bubble and its gradient tend to zero
on every face of codimension at least~$2$.
\end{proof}

The singularity is the same as on the triangle. For
$j\in S_\alpha\setminus\{i\}$ take $y$ in the relative interior of
$F_i\cap F_j$. On the slice $\lambda_i=x$, $\lambda_j=z$,
$\lambda_\ell=(1-x-z)\lambda_\ell(y)$ for $\ell\ne i,j$, we have
$b_i/\sigma=z/(x+z)+O(x+z)$ and $b_\ell/\sigma=O(x+z)$ for $\ell\ne i,j$.
Hence
\[
 B_{\alpha i}
  =\left(\prod_{\ell\ne i,j}\lambda_\ell(y)^{\alpha_\ell}\right)
    \frac{xz^2}{x+z}+O((x+z)^3)
 \qquad (x,z\ge0,\ x+z\to0).
\]
The leading term is homogeneous of degree~$2$ but is not a polynomial,
so there is no second-order Taylor expansion at $y$.

On a face of codimension~$2$ we ask only for first derivatives.
On a face $G_J$ of higher codimension the order $r_s$ increases,
but so does the order of vanishing in~\eqref{eq:sz-decay}. More
precisely, for $s=|J|\ge2$ and $y\in G_J$ we take the Taylor
polynomial $P_y$ of $v$ of order $r_s$ in the sense of Peano, i.e.,
\begin{equation}\label{eq:sz-jet}
 v(y+z)=P_y(z)+o(|z|^{r_s})\qquad (z\to0,\ y+z\in T).
\end{equation}
Uniqueness among polynomials of degree at most $r_s$ follows by
restriction to rays in an open cone of inward directions. We put
$D^m v(y)=D^mP_y(0)$ for $m\le r_s$.

For every bubble in~\eqref{eq:sz-split} we have $P_y=0$, since
$t_J(y+z)\le C_T|z|$ and $\alpha(J)>r_s$. By~\eqref{eq:sz-decay}
with $m=1$ the Taylor polynomial of its gradient through order
$r_s-1$ is zero as well. The same holds for the cell bubbles.
Thus only the part in $V_{\mathrm p}(T)$ contributes to these
derivatives, and on a facet containing $G_J$ we
restrict $P_y$ and $\nabla P_y$ to the facet.

\subsection{Polynomial moments on a simplex}

To find the moments on a face we have to exclude the monomials
whose coefficients are already determined by the DOFs on its
boundary. We recall the decomposition of~\cite{HuLinWu} for this
purpose.

Let $K$ be an $n$-simplex with vertex index set $A$ and barycentric
coordinates $\mu$. For $J\subsetneq A$ put $s=|J|$, $L=A\setminus J$
and $H_J=\{x\in K:\mu_j(x)=0,\ j\in J\}$. On $H_J$ we take normal
derivatives through order $u_s$. Here $\mathbf u=(u_1,\ldots,u_n)$
consists of nonnegative integers with $u_{s+1}\ge2u_s$, and
$p>2u_n$. Put $u_0=0$.

A monomial $\mu^\alpha$ of degree $p$ can contribute to the DOFs
on $H_J$ only if $\alpha(J)\le u_s$. Choose such a $J$ of largest cardinality
$s$, allowing $J=\varnothing$. Then $J$ contains every $J'$ with
$\alpha(J')\le u_{|J'|}$. Otherwise $\alpha(J\cup J')\le2u_s<p$,
so $J\cup J'$ is proper and $u_{|J\cup J'|}\ge2u_s$, contradicting
maximality. We assign $\mu^\alpha$ to this unique face $H_J$ of
least dimension.

Write $\mu^\alpha=\mu_J^\gamma\mu_L^\beta$, $|\gamma|=m=\alpha(J)$.
On $H_J$ the first nonzero derivatives are of order $m$ and are
multiples of $\mu_L^\beta$. To exclude all proper subfaces
$H_{J\cup D}$ we must have $m+\beta(D)>u_{s+|D|}$ for each of them.
Thus for $0\le m\le u_s$ the test space on $H_J$ is
\begin{equation}\label{eq:sz-test}
 M_{J,m}(p,\mathbf u)=\operatorname{span}
 \left\{\mu_L^\beta:
 \begin{array}{l}
   \beta\in\mathbb N_0^L,\quad|\beta|=p-m,\\
   \beta(D)>u_{s+|D|}-m
        \quad(\varnothing\ne D\subsetneq L)
 \end{array}\right\}.
\end{equation}
Write $\langle f\rangle_H$ for the mean on $H$, interpreted as
evaluation at a vertex. For an orthonormal basis $n_1,\ldots,n_s$
of the normal space to $H_J$ in the affine hull of $K$, set
$D_N^\theta=\partial_{n_1}^{\theta_1}\cdots\partial_{n_s}^{\theta_s}$.

\begin{lemma}[Polynomial moments]\label{lem:sz-poly}
The moments
\begin{equation}\label{eq:sz-poly-data}
 \big\langle (D_N^\theta v)q\big\rangle_{H_J},
 \qquad |\theta|=m,\qquad q\in M_{J,m}(p,\mathbf u),
\end{equation}
taken over all faces and orders above, with $q$ ranging over the
monomials in~\eqref{eq:sz-test}, are unisolvent on $P_p(K)$.
Those on the proper faces are unisolvent
on the span of the monomials assigned to them and vanish on the
monomials assigned to $K$.
\end{lemma}

\begin{proof}
Start at the vertices and proceed in order of increasing dimension,
taking the derivatives on each face in increasing order. If a
monomial contributes to a moment of order $m$ on $H_J$, then
$\alpha(J)\le m$. It has therefore been assigned to a subface of
$H_J$ or to $H_J$ itself with order at most $m$. The matrix is
block lower triangular.

In the diagonal block all $m$ derivatives must fall on $\mu_J^\gamma$.
Thus the block is the tensor product of the Gram matrix of the
monomials in~\eqref{eq:sz-test} and
\[
 \big(D_N^\theta\mu_J^\gamma|_{H_J}\big)_{|\theta|=|\gamma|=m}.
\]
The first matrix is positive definite since the monomials of fixed
homogeneous degree are linearly independent. For the second, fix
$y\in H_J$. On the affine subspace $y+\operatorname{span}\{n_1,\ldots,n_s\}$
normal to $H_J$, the $\mu_j$, $j\in J$, are linear coordinates with
origin $y$. In these coordinates the matrix is diagonal with entries
$\gamma!$, and the change of coordinates is nonsingular. For $K$
itself only the Gram matrix remains.
\end{proof}

\subsection{Degrees of freedom and unisolvence}

Take $K=T$, $p=k$ and $\mathbf u=\mathbf r$ in Lemma~\ref{lem:sz-poly},
and write $M_{J,m}$ for the test spaces. The monomials assigned to
$T$ itself have precisely the indices $\mathcal A$
of~\eqref{eq:sz-residual}. Thus the moments on the proper faces
determine the part in $V_{\mathrm p}(T)$.

For the normal derivative on $F_i$ we proceed as on the
tetrahedron. By~\eqref{eq:sz-gradient},
$\partial_{\nu_i}B_{\alpha i}|_{F_i}=c_i\lambda^{\alpha-e_i}|_{F_i}$
with $c_i=\partial_{\nu_i}\lambda_i\ne0$ for a unit normal $\nu_i$.
Removing the common factor $c_i b_i$ gives the test space
\begin{equation}\label{eq:sz-q}
 Q_i=\operatorname{span}
 \left\{\left.\prod_{j\ne i}\lambda_j^{\alpha_j-1}\right|_{F_i}:
           \alpha\in\mathcal A,\ \alpha_i=1\right\}
       \subset P_{k-1-d}(F_i).
\end{equation}

\begin{definition}[Degrees of freedom]\label{def:sz-dofs}
On each proper face choose an orthonormal basis of its normal space.
The DOFs are the following moments, with $q$ ranging
over the indicated monomial basis of each test space.
\begin{align}
 &\big\langle (D_N^\theta v)q\big\rangle_{G_J},
   &&\varnothing\ne J\subsetneq I,\quad
      |\theta|=m\le r_{|J|},\quad q\in M_{J,m},
                          \label{eq:sz-dof-core}\\
 &\big\langle (\partial_{\nu_i}v) q\big\rangle_{F_i},
   &&i\in I,\quad q\in Q_i, \label{eq:sz-dof-facet}\\
 &\langle v q\rangle_T,
   &&q\in U(T).             \label{eq:sz-dof-cell}
\end{align}
For $|J|\ge2$ the derivatives in~\eqref{eq:sz-dof-core} are read
from~\eqref{eq:sz-jet}. At a vertex this gives the full Taylor
polynomial of degree $r_d$.
\end{definition}

\needspace{6\baselineskip}
\begin{theorem}[Construction and unisolvence]\label{thm:main}
Let $d\ge2$ and $k\ge 2^{d-1}+1$ be integers. On every $d$-simplex $T$,
the DOFs of Definition~\ref{def:sz-dofs} are unisolvent on the shape
function space $V_k(T)$ of Definition~\ref{def:sz-space}.
The sums in~\eqref{eq:sz-local} are direct, and
\begin{equation}\label{eq:sz-dim}
 \dim V_k(T)=\binom{k+d}{d}
   +\sum_{\alpha\in\mathcal A\setminus\mathcal C}(|S_\alpha|-1).
\end{equation}
For each facet $F$ of $T$ with unit normal $\nu_F$,
\begin{equation}\label{eq:sz-goal}
 \begin{gathered}
 P_k(T)\subset V_k(T)\subset C^1(\overline T)\cap W^{2,\infty}(T),\\
 \{(v|_F,\partial_{\nu_F}v|_F):v\in V_k(T)\}
     =P_k(F)\times P_{k-1}(F).
 \end{gathered}
\end{equation}
\end{theorem}

\begin{proof}
Let $v=p+\sum_i v_i+u$ with $p\in V_{\mathrm p}(T)$,
$v_i\in R_i(T)$, $u\in U(T)$, and suppose that $v$ satisfies the
homogeneous interpolation conditions. The moments~\eqref{eq:sz-dof-core}
vanish on the $v_i$ by~\eqref{eq:sz-decay}
and on $u$ by~\eqref{eq:sz-residual}. Hence $p=0$ by
Lemma~\ref{lem:sz-poly}.

On $F_i$ only $v_i$ contributes to the normal derivative. Write
$\partial_{\nu_i}v_i=c_i b_i q_i$ with $q_i\in Q_i$. Taking $q=q_i$
in~\eqref{eq:sz-dof-facet} gives
$\langle b_i q_i^2\rangle_{F_i}=0$, so that $q_i=0$. Since the
monomials in~\eqref{eq:sz-q} are linearly independent, the corresponding
bubble coefficients in $v_i$ all vanish. Finally,
\eqref{eq:sz-dof-cell} with $q=u$ gives $u=0$.

In each group the number of DOFs equals the number
of generators. This proves unisolvence and shows that the sums
in~\eqref{eq:sz-local} are direct. Replacing each
$\lambda^\alpha$, $\alpha\in\mathcal A\setminus\mathcal C$, by its
$|S_\alpha|$ summands gives~\eqref{eq:sz-dim}.

By~\eqref{eq:sz-sum} and Lemma~\ref{lem:sz-reg} we have the
inclusions in~\eqref{eq:sz-goal} and the two traces have degrees at
most $k$ and $k-1$. Conversely, write $x=y+t\nu_F$ with $y$ in
the affine hull of $F$. For any $g\in P_k(F)$ and $h\in P_{k-1}(F)$
the polynomial $g(y)+t h(y)$ belongs to $P_k(T)$ and has traces
$g$ and $h$ on $F$.
\end{proof}

\needspace{11\baselineskip}
\section{Conformity, approximation and dimension}\label{sec:assembly}
\subsection{Determination of the two traces}

In the proof of Theorem~\ref{thm:tetconf} the vertex and edge DOFs
determined the quartic normal derivative on $f_i$ up to a term in
$b_iP_1(f_i)$. We show that on $F_i$ the corresponding space is
$b_iQ_i$.

\begin{theorem}\label{thm:sz-traces}
For $v\in V_k(T)$ the DOFs on $F_i$ and its subfaces determine
$v|_{F_i}$ and $\partial_{\nu_i}v|_{F_i}$. Those determining
$v|_{F_i}$ are precisely the DOFs of the polynomial
$C^1$ element in dimension $d-1$.
\end{theorem}

\begin{proof}
A subface $G_J$ of codimension $t\ge1$ in $F_i$ has $i\in J$ and
$|J|=t+1$. Since all components of the normal derivatives occur
in~\eqref{eq:sz-dof-core}, we may choose an orthonormal basis of the
normal space to $G_J$ within the affine hull of $F_i$ and supplement
it by $\nu_i$.

By~\eqref{eq:sz-jet} and the expansion of $\nabla v$, the first $t$
directions give the derivatives of $v|_{F_i}$ through order $r_{t+1}$
and of $\partial_{\nu_i}v|_{F_i}$ through order $r_{t+1}-1$. Thus we have
\begin{equation}\label{eq:sz-profiles}
 \begin{array}{c|c|c}
     \text{trace}&\text{degree}&
       \text{order on a face of codimension }t\text{ in }F_i\\ \hline
     v & k & \rho_t=r_{t+1}=2^{t-1}\\
     \partial_{\nu_i}v & k-1 & \eta_t=r_{t+1}-1=2^{t-1}-1
 \end{array}
\end{equation}
Both rows satisfy the hypotheses of Lemma~\ref{lem:sz-poly}.
For derivatives of order $m$ on $G_J$ the two test spaces are
$M_{J,m}$ and $M_{J,m+1}$, respectively. Indeed, in the second row
the degree in~\eqref{eq:sz-test} is $k-1-m$ and
$\eta_{t+|D|}-m=r_{t+1+|D|}-(m+1)$.
The moments against $M_{\{i\},0}$ complete the DOFs
for $v|_{F_i}$.

Suppose now that $v$ satisfies the homogeneous interpolation conditions
on $F_i$ and its subfaces.
By the lemma, the normal derivative is a linear combination of the
monomials assigned to $F_i$ itself in the second row. With
$L=I\setminus\{i\}$ these are the $\lambda_L^\beta$ for which
\begin{equation}\label{eq:sz-facetrest}
 |\beta|=k-1,\qquad
 \beta(D)>r_{|D|+1}-1\quad(\varnothing\ne D\subsetneq L).
\end{equation}
Adjoin $\alpha_i=1$ to $\beta$. Then~\eqref{eq:sz-facetrest} is
precisely~\eqref{eq:sz-residual} for $J=\{i\}\cup D$. The remaining
inequalities follow from $1>r_1$, $r_{t+1}-1\ge r_t$ for
$1\le t<d$, and $k-1>r_d$ for $J=L$.

Thus $\partial_{\nu_i}v|_{F_i}=b_i q$ with $q\in Q_i$.
The moment against $q$ gives $\langle b_i q^2\rangle_{F_i}=0$,
whence the normal derivative vanishes as well.
\end{proof}

\subsection{Assembly and interpolation}

Fix normal directions and a vertex numbering on each mesh face for
all adjacent simplices. Let $X_h$ consist of the functions whose
restriction to each $T\in\mathcal T_h$ belongs to $V_k(T)$ and whose
moments~\eqref{eq:sz-dof-core} and~\eqref{eq:sz-dof-facet} agree on
each common face. The moments~\eqref{eq:sz-dof-cell} are local to $T$.

\begin{theorem}[Conformity and interpolation]\label{thm:sz-global}
The global DOFs are unisolvent on $X_h\subset
C^1(\overline\Omega)\cap H^2(\Omega)$. For $u\in H^{k+1}(\Omega)$
the interpolant satisfies
\begin{equation}\label{eq:sz-interp}
 |u-\Pi_hu|_{H^2(\Omega)}
 \le C\left(\sum_{T\in\mathcal T_h}
           h_T^{2(k-1)}|u|_{H^{k+1}(T)}^2\right)^{1/2}
 \le C h^{k-1}|u|_{H^{k+1}(\Omega)}.
\end{equation}
Here $C$ depends only on $d$, $k$ and the shape regularity.
\end{theorem}

\begin{proof}
By Theorem~\ref{thm:main} the interpolation conditions determine a
unique function on each simplex. The value and the normal derivative agree
on each common facet by Theorem~\ref{thm:sz-traces}, and the tangential
derivatives agree by differentiation of the common trace. Thus the
gradient is continuous and its weak derivatives are the piecewise
derivatives, which belong to $L^2(\Omega)$.

Since the local interpolant $\Pi_T$ reproduces $P_k(T)$, scaling
and~\cite[Thm.~3.1.4 and (3.1.33)]{Ciarlet} reduce~\eqref{eq:sz-interp}
to a uniform bound on its pullback from $H^{k+1}(\widehat T)$ to
$H^2(\widehat T)$. Under $x=A_T\widehat x+c_T$, the shape functions
and test monomials pull back to their barycentric counterparts on
$\widehat T$. Means are preserved, so scaling each DOF of order $m$
by $h_T^m$ replaces $n_j$ by $h_T A_T^{-1}n_j$.
By shape regularity, $A_T/h_T$ and
the normal frames range over a compact set of admissible configurations.
Since $k+1>r_d+d/2$, the Sobolev embedding
$H^{k+1}(\widehat T)\hookrightarrow C^{r_d}(\overline{\widehat T})$
gives a uniform bound on the scaled DOFs.
Their matrix on a fixed basis of $V_k(\widehat T)$ depends continuously
on these parameters. By Theorem~\ref{thm:main}, this matrix is
nonsingular for every admissible configuration. As in~\cite[proof of
Thm.~6.1.3]{Ciarlet}, compactness therefore gives a uniform bound
on its inverse and hence on the pulled-back interpolant.
\end{proof}

\subsection{The clamped biharmonic problem}

For the clamped plate take $X_{h,0}=X_h\cap H_0^2(\Omega)$. On
each boundary facet $F$ we impose homogeneous interpolation conditions
for both traces in~\eqref{eq:sz-profiles}. For example, when $r_d\ge2$ the
conditions on $F$ alone leave the second normal derivative at its
vertices free.

Let $f\in H^{-2}(\Omega)$ and let $u\in H_0^2(\Omega)$ solve
\[
 a(u,v)=\langle f,v\rangle\quad(v\in H_0^2(\Omega)),\qquad
 a(u,v)=\int_\Omega D^2u:D^2v\,dx .
\]
Let $u_h\in X_{h,0}$ solve the same problem with tests in $X_{h,0}$.

\begin{corollary}\label{cor:plate}
If $u\in H^{k+1}(\Omega)$, then
$\|D^2(u-u_h)\|_{L^2(\Omega)}\le C h^{k-1}|u|_{H^{k+1}(\Omega)}$.
\end{corollary}
\begin{proof}
Since $u$ and $\partial_\nu u$ vanish on each boundary facet, so do
their tangential derivatives in the interpolation conditions for
the two traces.
Thus $\Pi_hu\in X_{h,0}$ by Theorem~\ref{thm:sz-traces}. By Galerkin
orthogonality $\|D^2(u-u_h)\|_{L^2}\le\|D^2(u-\Pi_hu)\|_{L^2}$,
and the assertion follows from~\eqref{eq:sz-interp}.
\end{proof}

\subsection{The number of degrees of freedom}\label{sec:examples}

Let $f_s$ be the number of mesh faces of codimension $s$, with
$f_0=|\mathcal T_h|$. On a face $G_J$ of codimension $s\ge1$ there
are $\binom{s+m-1}{m}$ normal derivatives of order $m$. Thus
\eqref{eq:sz-dof-core} gives on $G_J$
\[
 N_s=\sum_{m=0}^{r_s}\binom{s+m-1}{m}\dim M_{J,m}
\]
DOFs. Adding the moments of the normal derivative on
each facet and the cell moments, and counting each DOF
only once, we obtain
\begin{equation}\label{eq:sz-global-dim}
  \dim X_h=f_0\dim U(T)+f_1\dim Q_i+\sum_{s=1}^d f_sN_s .
\end{equation}

On a triangle with $k=3$ the only monomial to be split is $b_T$,
and~\eqref{eq:sz-split} gives the three bubbles
of~\eqref{eq:triangle-intro}. On a tetrahedron with $k=5$ the four
monomials $b_T\lambda_j$ give just the $12$~bubbles of~\eqref{eq:tetb}.
Thus we recover the spaces of Sections~\ref{sec:triangles}
and~\ref{sec:tetra}.

The edge moments can be replaced by the midpoint values used there.
On an edge of a triangle the interpolation conditions at the vertices
determine the quadratic normal derivative up to a multiple of the edge
bubble. On an edge of a tetrahedron the vertex DOFs fix the value
and first derivative of each quartic normal derivative at both
endpoints, leaving only a multiple of the squared edge bubble.
In either case the weight in the moment is positive inside the edge, so
the moment and the midpoint value determine the same coefficient.
On a triangular face $Q_i=P_1(f_i)$ as in Definition~\ref{def:tetdata}(iv).

Let us return to the four-simplex with $k=9$ and
$\mathbf r=(0,1,2,4)$. Of the $65$ monomials left in
Section~\ref{sec:construction}, those contributing to the normal
derivative on $F_i$ have $\alpha_i=1$. The other four exponents
are positive and sum to $8$. Of the $\binom73$ possibilities we
exclude the four permutations of $(5,1,1,1)$. Thus $Q_i$ is spanned
by the $31$ barycentric quartics obtained by omitting the four pure
fourth powers. Since $b_T^2$ has degree~$10$, there are no cell
bubbles. Hence
\[
 \dim V_9(T)=\underbrace{715-65}_{\dim V_{\mathrm p}(T)}
             +5\cdot31=805 .
\]
Counting instead by faces gives
\[
\begin{array}{lrlr}
\toprule
 \text{entity}&\text{number}&\text{DOFs per entity}&\text{total}\\ \midrule
 \text{vertex} &5&\binom{8}{4}=70 &350\\
 \text{edge} &10&3\cdot1+6\cdot2=15&150\\
 \text{triangle} &10&1+2\cdot6=13&130\\
 \text{tetrahedral facet} &5&4+31=35&175\\
 \text{cell} &1&0&0\\ \midrule
 &&\dim V_9(T)&805\\ \bottomrule
\end{array}
\]
Of the $35$ moments on a tetrahedral facet $F$, $4$ are for the
value and $31$ for the normal derivative. Counting the DOFs for
each trace in order of increasing face dimension gives
\[
 \begin{aligned}
 \dim P_9(F)&=4\cdot35+6\cdot8+4\cdot7+4=220,\\
 \dim P_8(F)&=4\cdot20+6\cdot5+4\cdot6+31=165 .
 \end{aligned}
\]
The interpolation error in $H^2$ is of order~$8$.
In dimension~$5$, with $k=17$, the $22\,362$ DOFs
in~\eqref{eq:sz-dof-core}, the $1\,150$ moments of the normal derivative
on each of the six facets and the $252$ cell moments give a total
of $29\,514$ DOFs.

\subsection{Comparison with the Hu--Lin--Wu element}
\label{sec:sz-comparison}

The lowest degree of the ISZ element in dimension $d$ is that
of the polynomial Hu--Lin--Wu (HLW) element~\cite{HuLinWu} in
dimension $d-1$, since we use the latter on the facets. Thus
\[
  k_{\mathrm{ISZ}}=2^{d-1}+1,\qquad k_{\mathrm{HLW}}=2^d+1 .
\]
Table~\ref{tab:sz-hlw} gives the corresponding local dimensions
$N_{\mathrm{ISZ}}$ of~\eqref{eq:sz-dim} and
$N_{\mathrm{HLW}}=\binom{k_{\mathrm{HLW}}+d}{d}$.
The last column gives the reduction relative to $N_{\mathrm{HLW}}$.

\begin{table}[!htb]
\centering
\caption{DOFs per simplex before assembly.}
\label{tab:sz-hlw}
\medskip
\begin{tabular*}{\linewidth}{@{\extracolsep{\fill}}crrrrr@{}}
\toprule
 & \multicolumn{2}{c}{ISZ}
 & \multicolumn{2}{c}{HLW} & \\
\cmidrule(lr){2-3}\cmidrule(lr){4-5}
$d$ & Degree & Local DOFs & Degree & Local DOFs & Reduction \\
\midrule
2 &  3 &          $12$ &  5 &             $21$ & $42.9\%$ \\
3 &  5 &          $64$ &  9 &            $220$ & $70.9\%$ \\
4 &  9 &         $805$ & 17 &         $5\,985$ & $86.5\%$ \\
5 & 17 &     $29\,514$ & 33 &       $501\,942$ & $94.1\%$ \\
6 & 33 & $3\,622\,283$ & 65 & $143\,218\,999$ & $97.5\%$ \\
\bottomrule
\end{tabular*}
\end{table}

In four dimensions, for instance, the number of DOFs
drops from $5\,985$ to $805$ and the order of approximation in
$H^2$ from $16$ to $8$. At a common degree
$k\ge2^d+1$ the ISZ element has at least as many DOFs
as the HLW element, since $P_k(T)\subset V_k(T)$.

\needspace{6\baselineskip}
\begin{proposition}[Growth of the local dimension]\label{prop:ratio}
At the degrees of Table~\ref{tab:sz-hlw} the ratio
$N_{\mathrm{ISZ}}/N_{\mathrm{HLW}}$ is of order $2^{-d}$ as $d\to\infty$.
\end{proposition}
\begin{proof}
Write $k=2^{d-1}+1$. Since each monomial produces at most three
functions,~\eqref{eq:sz-dim} gives
$\binom{k+d}{d}\le N_{\mathrm{ISZ}}\le 3\binom{k+d}{d}$.
The ratio of the two polynomial dimensions is
\[
 \frac{\binom{k+d}{d}}{\binom{2k-1+d}{d}}
 =2^{-d}\prod_{j=1}^d\left(1+\frac{j+1}{2k-1+j}\right).
\]
The logarithm of the product lies between zero and $C d^2/k$,
which tends to zero.
\end{proof}

After assembly the comparison depends also on the triangulation.
In dimension~$4$, before imposing boundary conditions, we have
\[
 \begin{aligned}
 \dim X_h^{\mathrm{ISZ}}  &=70f_4+15f_3+13f_2+35f_1,\\
 \dim X_h^{\mathrm{HLW}} &=495f_4+105f_3+111f_2+205f_1+325f_0 .
 \end{aligned}
\]
The first equality follows from the count above and the second from
Lemma~\ref{lem:sz-poly} with $p=17$ and $\mathbf u=(1,2,4,8)$.

\section{The divergence-free Stokes element IGN}\label{sec:stokes}
\subsection{Motivation}

We return to two dimensions and assume that $\Omega$ is a simply
connected polygon. We consider the Stokes problem
\begin{equation}\label{eq:stokes}
 -\Delta u+\nabla p=f\quad\text{in }\Omega,\qquad
 \operatorname{div} u=0\quad\text{in }\Omega,\qquad u=0\quad\text{on }\partial\Omega,
\end{equation}
in its velocity--pressure form. Find $(u,p)\in H_0^1(\Omega)^2
\times L_0^2(\Omega)$ such that
\begin{equation}\label{eq:stokesweak}
 (\nabla u,\nabla v)-(p,\operatorname{div} v)=(f,v)
 \qquad\text{and}\qquad (\operatorname{div} u,q)=0
\end{equation}
for all $(v,q)\in H_0^1(\Omega)^2\times L_0^2(\Omega)$, where the
subscript zero on $L^2$ denotes zero mean.

If the discrete spaces satisfy $\operatorname{div} V_h\subset Q_h$, we may take
$q_h=\operatorname{div} u_h$ in the discrete continuity equation and obtain
$\operatorname{div} u_h=0$. The classical example is the Scott--Vogelius
pair~\cite{ScottVogelius}. For $k\ge4$ on a plane triangulation, the
divergence maps the continuous piecewise $P_k$ velocities in
$H_0^1(\Omega)^2$ onto the discontinuous piecewise $P_{k-1}$ pressures
of mean zero satisfying the alternating sum conditions at singular
vertices~\cite{ScottVogeliusInverse}. On three-dimensional Freudenthal
meshes, a uniformly bounded right inverse of the divergence gives
inf-sup stability for the quartic and quintic Scott--Vogelius
pairs~\cite{LiFreudenthal}.

On general triangulations, the conservative pair in~\cite{LiuZhang}
combines enriched piecewise linear velocities with piecewise constant
pressures. The pair in~\cite{ZengZhangZhang} combines $H(\operatorname{div})$-conforming
piecewise quadratic velocities with discontinuous piecewise linear
pressures. The two schemes in~\cite{LiuZengZhang}
use piecewise quadratic pressures and achieve second-order accuracy
for the velocity in the energy norm. Here we seek second-order
accuracy in $H^1$ on undivided triangles with piecewise constant
pressures.

The link between stream functions and divergence-free velocities is
expressed by a Stokes complex. For a nonconforming complex on
quadrilateral grids see~\cite{ZhangStokes}, and for conforming
complexes in two dimensions see~\cite{ChristiansenHu}. A family of
three-dimensional Stokes complexes on tetrahedral meshes is given
in~\cite{HuZhangZhang}. Following~\cite{GuzmanNeilan}, we use the
exact sequence
\[
 0\longrightarrow H_0^2(\Omega)\xrightarrow{\operatorname{curl}}H_0^1(\Omega)^2
 \xrightarrow{\operatorname{div}}L_0^2(\Omega)\longrightarrow0,
\]
where $\operatorname{curl} z:=(\partial_2z,-\partial_1z)$. The divergence-free part of
$H_0^1(\Omega)^2$ is therefore discretised by the curls of $H_0^2$
elements. For the ISZ triangle this yields the velocity space
\begin{equation}\label{eq:w1}
 \begin{aligned}
 V_1(T):={}&P_1(T)^2+\operatorname{span}
   \{\operatorname{curl}(\lambda_i^2\lambda_j-\lambda_i\lambda_j^2):i<j\}\\
   &+\operatorname{span}\{\operatorname{curl}\widetilde B_j:0\le j\le2\}.
 \end{aligned}
\end{equation}

\subsection{The local element}

\begin{lemma}\label{lem:stdiv}
The sum on the right of~\eqref{eq:w1} is direct. There hold
\[
 \dim V_1(T)=12,\qquad
 \ker\operatorname{div}\cap V_1(T)=\operatorname{curl}\widetilde Z^s(T),
\]
the last space being of dimension $11$. Moreover $v|_e\in P_2(e)^2$
for every edge $e$ of $T$ and every $v\in V_1(T)$.
\end{lemma}
\begin{proof}
Since $\operatorname{curl}\widetilde Z^s(T)\subset V_1(T)$ and
$\operatorname{div}\operatorname{curl}=0$, the space $\operatorname{curl}\widetilde Z^s(T)$ is contained in
the kernel. It has dimension $12-1=11$, because $\widetilde Z^s(T)$
contains the constants and $\operatorname{curl} z=0$ forces $z$ to be constant.

Conversely, let $v\in V_1(T)$ satisfy $\operatorname{div} v=0$. Writing
$v=p+\sum_j c_j\operatorname{curl}\widetilde B_j$ with $p\in P_2(T)^2$ and
$c_j\in\mathbb R$, we get $\operatorname{div} p=0$, and a divergence-free quadratic
vector field is the curl of a cubic polynomial, $p=\operatorname{curl} r$ with
$r\in P_3(T)$. Hence $v=\operatorname{curl}(r+\sum_j c_j\widetilde B_j)$, and
$r\in P_3(T)\subset\widetilde Z^s(T)$, so that
$v\in\operatorname{curl}\widetilde Z^s(T)$. This proves the kernel identity.
Since $\operatorname{div} V_1(T)=P_0(T)$, the dimension is $11+1=12$,
which also proves directness. Finally,
$\nabla\widetilde B_j$ is normal to each edge and has quadratic
components there by Lemma~\ref{lem:tri-b}. All traces are therefore
at most quadratic.
\end{proof}

\begin{theorem}\label{thm:stlocal}
The DOFs
\begin{equation}\label{eq:stnodes}
 \Sigma_1:=\{v(a_j),v(m_j):j=0,1,2\}
\end{equation}
are unisolvent on $V_1(T)$.
\end{theorem}
\begin{proof}
By Lemma~\ref{lem:stdiv}, $|\Sigma_1|=\dim V_1(T)$, so it suffices
to prove uniqueness.

Suppose that $v\in V_1(T)$ satisfies the homogeneous interpolation
conditions associated with $\Sigma_1$. Since
$v|_{e_j}$ is a quadratic that vanishes at the two endpoints and at the
midpoint of $e_j$, $v$ vanishes on $\partial T$. The divergence of
$v$ is constant on $T$, and $\int_T\operatorname{div} v=\int_{\partial T}v\cdot\nu=0$
gives $\operatorname{div} v=0$. Again by Lemma~\ref{lem:stdiv}, $v=\operatorname{curl} w$ with
$w\in\widetilde Z^s(T)$. Since $\operatorname{curl} w=(\partial_2w,-\partial_1w)$
vanishes on $\partial T$, the tangential derivative of $w$ vanishes
on each edge, hence $w$ is constant on $\partial T$. Subtracting a
constant, we may assume that $w$ and $\nabla w$ vanish on $\partial T$.
Then all the DOFs of $w$ vanish, so that $w=0$ by
Theorem~\ref{thm:tri-uni}, and $v=0$.
\end{proof}

\begin{definition}[Improved Guzm\'an--Neilan element]
The local pair $(V_1(T),Q_1(T))$, with $Q_1(T):=P_0(T)$, is
denoted by IGN. The velocity DOFs are $\Sigma_1$
in~\eqref{eq:stnodes}. For the pressure we use the constant value on $T$.
\end{definition}

\subsection{The global spaces}

The traces of the velocities are quadratic on each edge, so that the
values at the two endpoints and at the midpoint determine them, and
the global spaces are defined by
\begin{align*}
 V_{1h}&:=\{v\in H_0^1(\Omega)^2:v|_T\in V_1(T)\ \text{for all }T\in\mathcal T_h\},\\
 Q_{1h}&:=\{q\in L_0^2(\Omega):q|_T\in P_0(T)\ \text{for all }T\in\mathcal T_h\}.
\end{align*}
Let $(u_h,p_h)$ denote the Galerkin solution of~\eqref{eq:stokesweak}
in $V_{1h}\times Q_{1h}$. Write
$\widetilde Z_h^s=\widetilde X_h\cap H_0^2(\Omega)$ and let
$\mathcal V_h^\circ,\mathcal E_h^\circ$ denote the interior vertices
and edges, respectively. In this section $|\cdot|_m$ denotes the
$H^m$ seminorm and $|\cdot|_0$ the $L^2$ norm.

\begin{theorem}\label{thm:stglobal}
We have
\[
 \dim V_{1h}=2|\mathcal V_h^\circ|+2|\mathcal E_h^\circ|,
\]
and the sequence
\begin{equation}\label{eq:stexact}
 0\longrightarrow\widetilde Z_h^s\xrightarrow{\operatorname{curl}} V_{1h}
   \xrightarrow{\operatorname{div}}Q_{1h}\longrightarrow0
\end{equation}
is exact.
\end{theorem}
\begin{proof}
The dimension follows by counting the free DOFs in
Theorem~\ref{thm:stlocal}.
The curl is injective on $\widetilde Z_h^s$ by the boundary condition
and its image lies in the kernel of the divergence by Lemma~\ref{lem:stdiv}.
Conversely, each $v_h$ in this kernel has a stream function
$z\in H_0^2(\Omega)$ since $\Omega$ is simply connected.
On each triangle $z$ differs only by a constant from the local stream
function in $\widetilde Z^s(T)$ given by Lemma~\ref{lem:stdiv}.
Thus $z\in\widetilde Z_h^s$.

Since $\dim\widetilde Z_h^s=3|\mathcal V_h^\circ|+|\mathcal E_h^\circ|$,
Euler's formula $|\mathcal E_h^\circ|-|\mathcal V_h^\circ|=|\mathcal T_h|-1$
gives surjectivity by the dimension count
\[
 \dim V_{1h}-\dim\widetilde Z_h^s=|\mathcal T_h|-1=\dim Q_{1h}.\qedhere
\]
\end{proof}

\subsection{Stability and error estimate}

\begin{lemma}\label{lem:fortin}
Let $P_h$ denote the $L^2$ projection onto $Q_{1h}$. There is a linear
map $F_{1h}:H_0^1(\Omega)^2\to V_{1h}$ such that
\[
 \operatorname{div} F_{1h}v=P_h\operatorname{div} v,\qquad |F_{1h}v|_1\le C|v|_1.
\]
\end{lemma}
\begin{proof}
Let $J_hv$ be the continuous piecewise linear Scott--Zhang
interpolant~\cite{ScottZhang} with zero boundary values. For an edge $e$ with
midpoint $m_e$, put
\[
 d_e=\frac{3}{2|e|}\int_e(v-J_hv)\,ds .
\]
Define $F_{1h}v$ by the interpolation conditions
$(F_{1h}v)(a)=J_hv(a)$ at each vertex $a$ and
$(F_{1h}v)(m_e)=J_hv(m_e)+d_e$ at each edge midpoint $m_e$.
These conditions are homogeneous on the boundary.
Since the traces are quadratic, Simpson's rule gives
$\int_e F_{1h}v\,ds=\int_e v\,ds$ on every edge.
The divergence of $F_{1h}v$ is constant on each triangle and hence is
the mean of $\operatorname{div} v$ there.

Let $\omega_T$ be the union of the triangles having
a vertex in common with $T$. The trace inequality and the local
approximation estimate for $J_h$ give, for $e\subset\partial T$,
\[
 |d_e|\le C|e|^{-1/2}\|v-J_hv\|_{L^2(e)}
          \le C|v|_{H^1(\omega_T)} .
\]
The $H^1$ seminorm on $T$ of $F_{1h}v-J_hv$ is bounded by
$C\sum_{e\subset\partial T}|d_e|$ by scaling. Indeed the contravariant Piola map takes the reference space
$\widehat V_1$ onto $V_1(T)$, since it carries scalar curls to curls
and preserves the polynomial summands. On a triangle scaled to unit
diameter the map and its inverse are uniformly bounded by shape
regularity. Summation, using the bounded overlap of the $\omega_T$,
proves the estimate.
\end{proof}

\needspace{6\baselineskip}
\begin{theorem}\label{thm:sterror}
The pair $(V_{1h},Q_{1h})$ is uniformly inf-sup stable.
If $u\in H^3(\Omega)^2$ and $p\in H^1(\Omega)$, then
\begin{equation}\label{eq:velocity}
 \begin{aligned}
 |u-u_h|_1&\le Ch^2|u|_3,\\
 |p-p_h|_0&\le C\bigl(h|p|_1+h^2|u|_3\bigr).
 \end{aligned}
\end{equation}
\end{theorem}
\begin{proof}
For $q_h\in Q_{1h}$ take $v\in H_0^1(\Omega)^2$ with
$\operatorname{div} v=q_h$ and $|v|_1\le C|q_h|_0$~\cite{Acosta}.
By Lemma~\ref{lem:fortin}, $v_h=F_{1h}v$ has the same divergence
and $|v_h|_1\le C|q_h|_0$. This proves the inf-sup condition.

Since $\operatorname{div} V_{1h}\subset Q_{1h}$, the discrete continuity equation
gives $\operatorname{div} u_h=0$. By Theorem~\ref{thm:stglobal}, $u_h$ is the
Galerkin projection of $u$ onto $\operatorname{curl}\widetilde Z_h^s$. Hence,
as in~\cite[\S\,3.3]{GuzmanNeilan},
\[
 |u-u_h|_1=\inf_{v_h\in\operatorname{curl}\widetilde Z_h^s}|u-v_h|_1 .
\]
Write $u=\operatorname{curl} z$ with $z\in H_0^2(\Omega)$. Since $u\in H^3(\Omega)^2$,
we have $z\in H^4(\Omega)$ and $|z|_4\le C|u|_3$. The interpolant
$\Pi_h z$ of Theorem~\ref{thm:tri-interp} preserves the homogeneous
boundary conditions. Taking $v_h=\operatorname{curl}(\Pi_h z)$ gives
\[
 |u-u_h|_1\le\|D^2(z-\Pi_hz)\|_{L^2(\Omega)}
 \le Ch^2|z|_4\le Ch^2|u|_3 .
\]

Let $P_h$ be the $L^2$ projection onto $Q_{1h}$. Subtracting the
velocity equations gives
\[
 (\operatorname{div} v_h,P_hp-p_h)=(\nabla(u-u_h),\nabla v_h)
 \qquad(v_h\in V_{1h}).
\]
By inf-sup stability, $|P_hp-p_h|_0\le C|u-u_h|_1$. Combining this
with $|p-P_hp|_0\le Ch|p|_1$ proves the pressure estimate.
\end{proof}

\begin{remark}[Comparison with the classical construction]
IGN has $12$~velocity DOFs per triangle, compared
with $21$ for the second-order element of~\cite[\S\,4]{GuzmanNeilan}.
It gives second-order velocity convergence with the same number of
DOFs as the lowest-order Guzm\'an--Neilan element.
\end{remark}

\begin{remark}[Enrichment for linear pressures]\label{rem:ign2}
Adding the quadratic fields gives
\begin{equation}\label{eq:w2}
 V_2(T):=V_1(T)+P_2(T)^2
   =P_2(T)^2+\operatorname{span}\{\operatorname{curl}\widetilde B_1,\operatorname{curl}\widetilde B_2\}.
\end{equation}
The identity $\widetilde B_0+\widetilde B_1+\widetilde B_2=b_T$
makes one curl redundant in~\eqref{eq:w2}. The classical space lacks
this redundancy.
The proof of Lemma~\ref{lem:stdiv} gives
$\ker\operatorname{div}\cap V_2(T)=\operatorname{curl}\widetilde Z^s(T)$,
and hence $\dim V_2(T)=11+3=14$. The pair $(V_2(T),P_1(T))$,
denoted by IGN2, thus uses $2$~additional velocity DOFs
per triangle and discontinuous piecewise linear pressure.

Since $V_1(T)$ and $V_2(T)$ have the same boundary traces, the space
$W:=V_2(T)\cap H_0^1(T)^2$ is two-dimensional. The divergence maps
$W$ onto $P_1(T)\cap L_0^2(T)$. Indeed, its kernel
lies in $V_1(T)$ and vanishes on the boundary, hence is zero by
Theorem~\ref{thm:stlocal}. The inverse is uniformly bounded by the
same scaling argument as in Lemma~\ref{lem:fortin}. A local correction
in $W$ therefore extends $F_{1h}$ to a Fortin map for IGN2 and proves
inf-sup stability. The two pairs give the same velocity, since their
global divergence-free spaces coincide. For $u\in H^3(\Omega)^2$ and $p\in H^2(\Omega)$,
the pressure $p_{2h}$ of IGN2 satisfies
\[
 |p-p_{2h}|_0\le Ch^2\bigl(|p|_2+|u|_3\bigr).
\]
\end{remark}

\medskip
\noindent\textit{Stokes flow.}
On the same meshes and with the same quadrature as in
Section~\ref{sec:triangles}, we choose $f$ in~\eqref{eq:stokes} so that
\[
 u=\operatorname{curl}\bigl(\sin^2(\pi x)\sin^2(\pi y)\bigr),
 \qquad p=x^2+y^2-\tfrac23 .
\]
For comparison we use the lowest-order Guzm\'an--Neilan (GN) pair
in the formulation of~\cite{DieningStornTscherpel}, obtained by
replacing $\widetilde B_j$ by $B_j$ in~\eqref{eq:w1}.

We also include the enrichment IGN2 of Remark~\ref{rem:ign2}.
IGN and IGN2 use $P_0$ and $P_1$ pressures, respectively, and give
the same velocity. All three pairs satisfy
$\|\operatorname{div}u_h\|_{L^2(\Omega)}<10^{-12}$.

\begin{figure}[!htb]
\centering
\includegraphics[width=\linewidth]{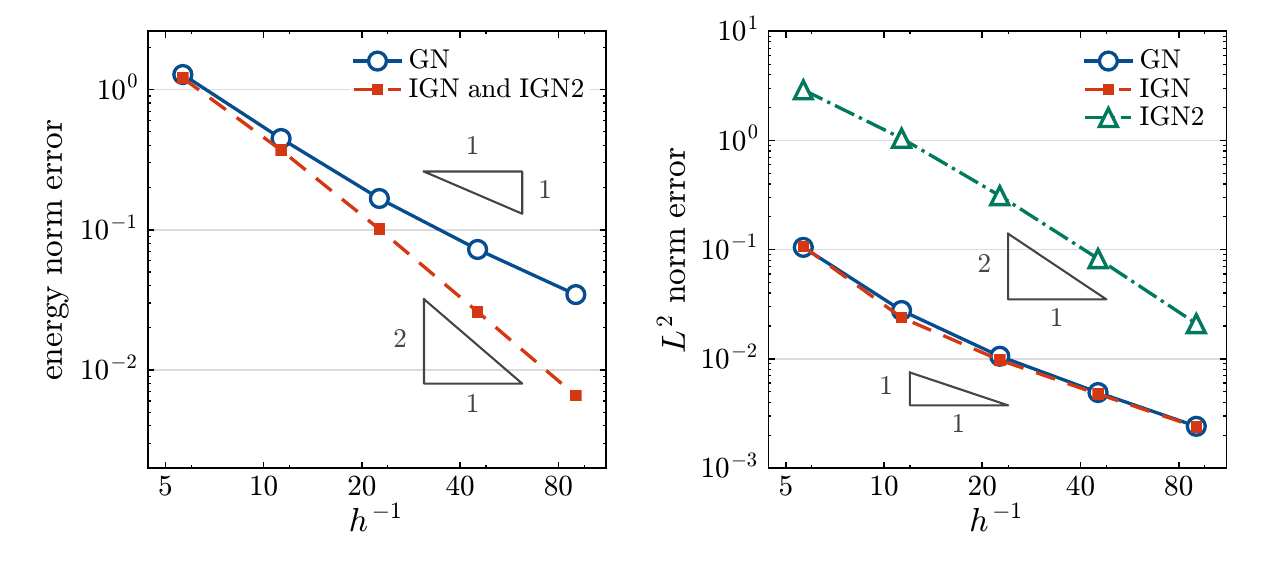}
\caption{Stokes errors $|u-u_h|_1$ (left) and $|p-p_h|_0$ (right).}
\label{fig:stokes}
\end{figure}

\needspace{23\baselineskip}
On the last refinement (Figure~\ref{fig:stokes}), the velocity rates are
$1.07$ for GN and $1.99$ for IGN and IGN2. The pressure error for
IGN2 is larger on these meshes but decays at rate $1.98$, compared
with $1.03$ for GN and $1.00$ for IGN.

\phantomsection
\pdfbookmark[1]{References}{szrefs}

\enlargethispage{1.5\baselineskip} % Keep the affiliation and both email addresses together.

\begin{thebibliography}{99}
\bibitem{Argyris}
J.~H. Argyris, I. Fried, D.~W. Scharpf,
\href{https://doi.org/10.1017/S000192400008489X}{The TUBA family of
plate elements for the matrix displacement method},
\emph{Aeronaut. J.} \textbf{72} (1968), 701--709.

\bibitem{BrambleZlamal}
J.~H. Bramble, M. Zl\'amal,
\href{https://doi.org/10.1090/S0025-5718-1970-0282540-0}{Triangular
elements in the finite element method},
\emph{Math. Comp.} \textbf{24} (1970), 809--820.

\bibitem{Zenisek}
A. \v{Z}en\'i\v{s}ek,
\href{https://doi.org/10.1016/0021-9045(73)90036-1}{Polynomial
approximation on tetrahedrons in the finite element method},
\emph{J. Approx. Theory} \textbf{7} (1973), 334--351.

\bibitem{Zhang3}
S. Zhang,
\href{https://doi.org/10.1016/j.apnum.2008.02.002}{A family of 3D
continuously differentiable finite elements on tetrahedral grids},
\emph{Appl. Numer. Math.} \textbf{59} (2009), 219--233.

\bibitem{HuLinWu}
J. Hu, T. Lin, Q. Wu,
\href{https://doi.org/10.1007/s10208-023-09627-6}{A construction of
$C^r$ conforming finite element spaces in any dimension},
\emph{Found. Comput. Math.} \textbf{24} (2024), 1941--1977.

\bibitem{ChenHuang}
L. Chen, X. Huang, Geometric decompositions of the simplicial lattice
and smooth finite elements in arbitrary dimension,
\href{https://arxiv.org/abs/2111.10712}{arXiv:2111.10712} (2021).

\bibitem{HuLinWuYuan}
J. Hu, T. Lin, Q. Wu, B. Yuan,
\href{https://doi.org/10.1090/mcom/4119}{The sharpness condition for
constructing a finite element from a superspline},
\emph{Math. Comp.} \textbf{95} (2026), 2185--2205.

\bibitem{WangXuMorley}
M. Wang, J. Xu,
\href{https://doi.org/10.1007/s00211-005-0662-x}{The Morley element
for fourth order elliptic equations in any dimensions},
\emph{Numer. Math.} \textbf{103} (2006), 155--169.

\bibitem{WangXu}
M. Wang, J. Xu,
\href{https://doi.org/10.1090/S0025-5718-2012-02611-1}{Minimal finite
element spaces for $2m$-th-order partial differential equations in $\mathbb R^n$},
\emph{Math. Comp.} \textbf{82} (2013), 25--43.

\bibitem{WuXu}
S. Wu, J. Xu,
\href{https://doi.org/10.1090/mcom/3361}{Nonconforming finite element
spaces for $2m$th order partial differential equations on $\mathbb R^n$
simplicial grids when $m=n+1$},
\emph{Math. Comp.} \textbf{88} (2019), 531--551.

\bibitem{LiWu}
J. Li, S. Wu,
\href{https://doi.org/10.1090/mcom/4142}{A construction of canonical
nonconforming finite element spaces for elliptic equations of any order
in any dimension}, \emph{Math. Comp.} \textbf{95} (2026), 2103--2127.

\bibitem{ChenHuangNCVEM}
L. Chen, X. Huang,
\href{https://doi.org/10.1090/mcom/3498}{Nonconforming virtual element
method for $2m$th order partial differential equations in $\mathbb R^n$},
\emph{Math. Comp.} \textbf{89} (2020), 1711--1744.

\bibitem{ChenHuangWeiVEM}
C. Chen, X. Huang, H. Wei,
\href{https://doi.org/10.1137/21M1440323}{$H^m$-conforming virtual
elements in arbitrary dimension},
\emph{SIAM J. Numer. Anal.} \textbf{60} (2022), 3099--3123.

\bibitem{CloughTocher}
R.~W. Clough, J.~L. Tocher,
\href{https://contrails.library.iit.edu/item/160951}{Finite element
stiffness matrices for analysis of plate bending},
in \emph{Matrix Methods in Structural Mechanics}, AFFDL-TR-66-80,
Wright-Patterson Air Force Base, Ohio, 1966, 515--545.

\bibitem{CiarletCT}
P.~G. Ciarlet,
\href{https://archive.numdam.org/item/M2AN_1974__8_2_19_0/}{Sur
l'\'el\'ement de Clough et Tocher},
\emph{RAIRO Anal. Num\'er.} \textbf{8} (1974), 19--27.

\bibitem{PowellSabin}
M.~J.~D. Powell, M.~A. Sabin,
\href{https://doi.org/10.1145/355759.355761}{Piecewise quadratic
approximations on triangles},
\emph{ACM Trans. Math. Software} \textbf{3} (1977), 316--325.

\bibitem{Alfeld}
P. Alfeld,
\href{https://doi.org/10.1016/0167-8396(84)90029-3}{A trivariate
Clough--Tocher scheme for tetrahedral data},
\emph{Comput. Aided Geom. Design} \textbf{1} (1984), 169--181.

\bibitem{LinSpeleersWu}
T. Lin, H. Speleers, Q. Wu, A construction of $C^r$ conforming finite
elements on the Alfeld split in any dimension,
\href{https://arxiv.org/abs/2604.03077}{arXiv:2604.03077} (2026).

\bibitem{Zienkiewicz}
O.~C. Zienkiewicz, \emph{The Finite Element Method in Engineering Science},
McGraw-Hill, London, 1971.

\bibitem{Ciarlet}
P.~G. Ciarlet, \emph{The Finite Element Method for Elliptic Problems},
North-Holland, Amsterdam, 1978, reprinted as Classics in Applied
Mathematics 40, SIAM, Philadelphia, 2002.

\bibitem{KouaBrou}
J.~C. Koua Brou, A. Le M\'ehaut\'e,
\href{https://doi.org/10.1016/j.jmaa.2009.03.004}{$C^r$ rational
splines over a triangulation},
\emph{J. Math. Anal. Appl.} \textbf{356} (2009), 429--440.

\bibitem{DieningStornTscherpel}
L. Diening, J. Storn, T. Tscherpel,
\href{https://doi.org/10.1016/j.camwa.2025.04.019}{Exact integration
for singular Zienkiewicz and Guzm\'an--Neilan finite elements with
implementation}, \emph{Comput. Math. Appl.} \textbf{191} (2025), 60--85.

\bibitem{Storn}
J. Storn, The singular Zienkiewicz tetrahedron: definition and
integration, \href{https://arxiv.org/abs/2608.27741}{arXiv:2608.27741} (2026).

\bibitem{GuzmanNeilan}
J. Guzm\'an, M. Neilan,
\href{https://doi.org/10.1090/S0025-5718-2013-02753-6}{Conforming and
divergence-free Stokes elements on general triangular meshes},
\emph{Math. Comp.} \textbf{83} (2014), 15--36.

\bibitem{ScottVogelius}
L.~R. Scott, M. Vogelius, Conforming finite element methods for
incompressible and nearly incompressible continua, in
\emph{Large-Scale Computations in Fluid Mechanics, Part~2},
Lectures in Appl. Math. \textbf{22}, Amer. Math. Soc., Providence,
RI, 1985, 221--244.

\bibitem{ScottVogeliusInverse}
L.~R. Scott, M. Vogelius,
\href{https://numdam.org/item/M2AN_1985__19_1_111_0/}{Norm estimates
for a maximal right inverse of the divergence operator in spaces of
piecewise polynomials}, \emph{M2AN Math. Model. Numer. Anal.}
\textbf{19} (1985), 111--143.

\bibitem{LiFreudenthal}
Y. Li, Inf-sup stability of Scott--Vogelius finite elements of degree
$\ge4$ on 3D Freudenthal meshes,
\href{https://hal.science/hal-05725347}{hal-05725347} (2026).

\bibitem{LiuZhang}
W. Liu, S. Zhang,
\href{https://doi.org/10.1007/s10915-022-01974-w}{A lowest-degree
conservative finite element scheme for incompressible Stokes problems
on general triangulations}, \emph{J. Sci. Comput.} \textbf{93} (2022),
Paper No.~28.

\bibitem{ZengZhangZhang}
H. Zeng, C.-S. Zhang, S. Zhang,
\href{https://doi.org/10.5802/smai-jcm.85}{A low-degree strictly
conservative finite element method for incompressible flows on general
triangulations}, \emph{SMAI J. Comput. Math.} \textbf{8} (2022), 225--248.

\bibitem{LiuZengZhang}
W. Liu, H. Zeng, S. Zhang,
\href{https://doi.org/10.4208/jcm.2509-m2024-0165}{Low-degree
$\mathcal{O}(h^2)$-accurate conservative finite element schemes for
incompressible Stokes problems on general triangulations},
\emph{J. Comput. Math.} \textbf{44} (2026), 917--947.

\bibitem{ZhangStokes}
S. Zhang,
\href{https://doi.org/10.1007/s00211-015-0749-y}{Stable finite element
pair for Stokes problem and discrete Stokes complex on quadrilateral
grids}, \emph{Numer. Math.} \textbf{133} (2016), 371--408.

\bibitem{ChristiansenHu}
S.~H. Christiansen, K. Hu,
\href{https://doi.org/10.1007/s00211-018-0970-6}{Generalized finite
element systems for smooth differential forms and Stokes' problem},
\emph{Numer. Math.} \textbf{140} (2018), 327--371.

\bibitem{HuZhangZhang}
K. Hu, Q. Zhang, Z. Zhang,
\href{https://doi.org/10.1137/20M1358700}{A family of finite element
Stokes complexes in three dimensions}, \emph{SIAM J. Numer. Anal.}
\textbf{60} (2022), 222--243.

\bibitem{ScottZhang}
L.~R. Scott, S. Zhang,
\href{https://doi.org/10.1090/S0025-5718-1990-1011446-7}{Finite element
interpolation of nonsmooth functions satisfying boundary conditions},
\emph{Math. Comp.} \textbf{54} (1990), 483--493.

\bibitem{Acosta}
G. Acosta, R.~G. Dur\'an, M.~A. Muschietti,
\href{https://doi.org/10.1016/j.aim.2005.09.004}{Solutions of the
divergence operator on John domains}, \emph{Adv. Math.}
\textbf{206} (2006), 373--401.
\end{thebibliography}
\end{document}